\documentclass[11pt,reqno]{amsart}
\usepackage{amsmath,amsthm,amssymb,bm,stmaryrd,amsxtra,mathscinet,enumitem,amsfonts,latexsym,mathtools}
\usepackage{mathrsfs}
\usepackage[all]{xy}
\usepackage{tikz}
\usepackage{comment}
\usepackage{eufrak}
\usepackage{yfonts}

\UseRawInputEncoding

\setlist[itemize]{leftmargin=2em}


\numberwithin{equation}{section}

\newtheorem{Thm*}{Theorem}[section]
\newtheorem{Thm}{Theorem}[section]
\newtheorem{Lem}[Thm]{Lemma}
\newtheorem{Cor}[Thm]{Corollary}
\newtheorem{Prop}[Thm]{Proposition}
\newtheorem{Prop*}[Thm*]{Proposition}
\newtheorem{Rem}[Thm]{Remark}
\newtheorem{Def*}[Thm*]{Definition}
\newtheorem{Def}[Thm]{Definition}

\newcommand{\C}{\mathbb{C}}           
\newcommand{\Z}{\mathbb{Z}}

\newcommand{\Hom}{\mathrm{Hom} \,}
\newcommand{\End}{\mathrm{End}}
\newcommand{\Ker}{\text{Ker} \,}

\newcommand{\id}{\mathrm{id}}

\newcommand{\cl}{\mathrm{cl}}

\newcommand{\fg}{{\mathfrak g}}
\newcommand{\fh}{{\mathfrak h}}

\newcommand{\fM}{\mathfrak M}
\newcommand{\fL}{\mathfrak L}

\newcommand{\ga}{\alpha}
\newcommand{\gb}{\beta}

\newcommand{\gl}{\lambda}

\newcommand{\gd}{\delta}
\newcommand{\gD}{\Delta}

\renewcommand{\ggg}{\gamma}
\newcommand{\gs}{\sigma}

\newcommand{\gee}{\varepsilon}

\newcommand{\gU}{\Upsilon}

\newcommand{\cC}{\mathcal{C}}
\newcommand{\cF}{\mathcal{F}}
\newcommand{\cP}{\mathcal{P}}

\newcommand{\cA}{\mathcal{A}}

\newcommand{\cE}{\mathcal{E}}

\newcommand{\cZ}{\mathcal{Z}}
\newcommand{\cV}{\mathcal{V}}
\newcommand{\cW}{\mathcal{W}}

\newcommand{\bfQ}{\mathbf{Q}}
\newcommand{\bfA}{\mathbf{A}}

\newcommand{\bfP}{\mathbf{P}}

\newcommand{\bfY}{\mathbf{Y}}
\newcommand{\bM}{\mathbf{M}}
\newcommand{\bv}{\mathbf{v}}
\newcommand{\bw}{\mathbf{w}}

\newcommand{\bP}{\mathbb{P}}

\newcommand{\bV}{\mathbb{V}}

\newcommand{\ol}{\overline}
\newcommand{\ul}[1]{\underline{#1}}
\newcommand{\wti}{\widetilde}

\newcommand{\Coh}{\mathrm{Coh}}
\newcommand{\DCoh}{\mathrm{DCoh}}
\newcommand{\DCohh}[1]{\mathrm{D}^{#1}\Coh}
\newcommand{\rb}{\mathrm{b}}
\newcommand{\rs}{\mathrm{s}}
\renewcommand{\Hom}{\mathrm{Hom}}
\newcommand{\bVI}{\bV_{\! I}}

\newcommand{\crit}{\mathrm{crit}}
\newcommand{\Tr}{\mathrm{Tr}}
\newcommand{\Vect}{\mathrm{Vect}}

\title[Critical $K$-theory, snake modules, and minimal affinizations]
{Critical $K$-theory, snake modules, and minimal affinizations}

\author[K.~Naoi]{Katsuyuki Naoi}
\address[K.~Naoi]{%
Institute of Engineering \\
Tokyo University of Agriculture and Technology\\
2-24-16 Naka-cho, Koganei-shi, Tokyo 184-8588, JAPAN}
\email{naoik@cc.tuat.ac.jp}


\begin{document}

\begin{abstract}
  In this paper, we study geometric realizations of finite-dimensional simple modules over 
  quantum loop algebras via critical $K$-theory. 
  Extending the construction of Varagnolo and Vasserot \cite{varagnolo2023non}, we introduce a family of potentials on triple quiver varieties 
  and establish a sufficient condition, 
  formulated in terms of generalized preprojective algebras, 
  for simple modules to be realized as the corresponding critical $K$-groups. 
  As applications, we obtain geometric realizations of all snake modules of types $A$ and $B$, 
  as well as certain minimal affinizations of types $C$, $F_4$, and $G_2$. 
  As a byproduct, we obtain a sufficient condition for a finite-dimensional simple module to be special.
\end{abstract}

\maketitle

\section{Introduction}

 Let $\mathfrak g$ be a complex simple Lie algebra, and fix $\zeta\in\mathbb C^\times$ that is not a root of unity.
 The finite-dimensional representation theory of the quantum loop algebra $U_\zeta(L\mathfrak g)$ has been extensively studied from various perspectives over the past few decades.
 One particularly successful approach is the geometric one.
 Geometric realizations of finite-dimensional $U_\zeta(L\mathfrak{g})$-modules provide a powerful means of studying their representation-theoretic properties
 in terms of geometric invariants.

 Nakajima's construction of standard modules \cite{nakajima2001quiver} is a prime example of this approach.
 When $\mathfrak g$ is of simply laced type, Nakajima constructed an action of $U_q(L\mathfrak g)$ 
 on the equivariant $K$-groups of quiver varieties by convolution. 
 After specialization, this construction yields standard modules.
 The geometry of graded quiver varieties also provides an algorithm for computing the $q$-characters of their simple quotients
 using intersection cohomology \cite{nakajima2004quiver}. 
 The construction itself, however, applies only in the simply laced case.

 In \cite{varagnolo2023non}, Varagnolo and Vasserot proposed a geometric approach that is also applicable to non-simply laced types. 
 Their construction is based on the critical $K$-theory of triple quiver varieties and depends on the choice of a function called a potential.
 For suitable choices of potential, they realized Kirillov--Reshetikhin modules as critical $K$-groups of graded triple
 quiver varieties. 
 This realization was new even in the simply laced case.

 Two well-known generalizations of Kirillov--Reshetikhin modules are minimal affinizations, introduced by Chari and Pressley \cite{MR1367675,MR1347873,MR1402568}, 
 and snake modules of types $A$ and $B$, introduced by Mukhin and Young \cite{zbMATH06084095}.
 It is therefore natural to ask whether the construction of Varagnolo and Vasserot can be extended to these families. 
 One of the main purposes of this paper is to address this question. 
 As consequences of our main theorem, we show that all snake modules of types $A$ and $B$, 
 as well as certain minimal affinizations of types $C$, $F_4$, and $G_2$, can be realized as critical $K$-groups.

 To this end, we associate a potential $f_{\ul{R}}$ to a sequence $\ul{R} = (R_1,\ldots,R_p)$ of homogeneous elements
 of the path algebra of a triple quiver.
 By adapting the arguments of \cite{varagnolo2023non},
 we show that, under relatively mild conditions on $\ul{R}$,  the critical $K$-groups 
 \[ K\bigl(\wti{\fM}^{\bullet}(W), f_{\ul{R}}\bigr)_{\wti{\fL}^{\bullet}(W)} \ \ \ \text{and} \ \ \ K\bigl(\wti{\fM}^{\bullet}(W),f_{\ul{R}}\bigr)
 \]
 admit $U_\zeta(L\fg)$-module structures (Corollary \ref{Cor:localization}), where $\wti{\fM}^{\bullet}(W)$ is the graded triple quiver variety 
 and $\wti{\fL}^\bullet(W)$ is the fiber over zero of
 the projective morphism $\wti{\fM}^\bullet(W) \to \wti{\fM}_0^\bullet(W)$.
 The construction of \cite{varagnolo2023non} is recovered as a special case by taking each $R_k$ to be
 either $0$ or a trivial path.

 Our main result (Theorem~5.11) gives a sufficient condition on $\ul{R}$ for the above critical $K$-groups to realize simple modules.
 Interestingly, this condition is formulated in terms of a generalized preprojective algebra introduced by Geiss, Leclerc, and Schr\"oer \cite{geiss2017quivers}.
 By directly verifying this condition, we obtain critical $K$-theoretic realizations of the snake modules and minimal affinizations mentioned above.

 The proof of the theorem is based on showing that the modules are \textit{special}, that is, each has a unique dominant $\ell$-weight and the corresponding $\ell$-weight space is $1$-dimensional,
 which implies that they are simple.
 As a byproduct of the proof, we obtain a sufficient condition for the simple module associated with a given dominant $\ell$-weight
 to be special, expressed in terms of a generalized preprojective algebra (Corollary \ref{Cor:Corollary}).

 The paper is organized as follows. In Section~2, we review critical
 $K$-theory and its convolution product. In Section~3, we recall some basic facts about
 quantum loop algebras and their modules that will be used in the sequel. 
 In Section~4, we review triple quiver varieties and their graded versions. 
In Section~5, we construct the potentials $f_{\ul{R}}$ and prove our main theorem, which gives
 a sufficient condition for the critical $K$-groups to realize simple modules. 
In Section~6, we verify the condition for snake modules and for the minimal affinizations considered in this paper.\\

\noindent\textbf{Acknowledgments.}\ \ \
The author was supported by JSPS Grant-in-Aid for Scientific Research (C) No.~24K06663.\\

\noindent\textbf{Declaration of AI use.} \ \ \ 
The author used ChatGPT (OpenAI) during the preparation of this paper to assist with English language editing, literature searches,
and exploratory calculations involving generalized preprojective algebras.
It was also used to assist in exploring mathematical ideas and checking mathematical arguments.
The author has reviewed and verified the relevant outputs and takes full responsibility for the content, correctness, and results of this paper.


\section{Critical $K$-theory} \label{Section:critial_convolution}

In this section, we briefly recall critical $K$-theory, mainly to fix notation.
Most of the results recalled here can be found in \cite{varagnolo2023non} and the references therein.
All schemes are assumed to be separated and locally of finite type over $\C$,
and by a point we always mean a closed point.
Zero loci of regular functions are understood scheme-theoretically.
Given a scheme $X$ with an action of an affine algebraic group $G$, let $\Coh_G(X)$ denote the category of $G$-equivariant coherent sheaves on $X$,
and $\DCohh{\rb}_G(X)$ its bounded derived category. 
By $\otimes$ we denote the tensor product over $\C$.

\subsection{Derived factorization categories}\label{Subsection:Derived_factorization_categories}

Let $G$ be an affine algebraic group.
For simplicity, \textit{we assume that $G$ is reductive} throughout the paper.

\begin{Def}\label{Def:LG_model}\normalfont
 We say that a pair $(X,f)$ is a \textit{$G$-equivariant LG-model} if the following conditions are satisfied:
 \begin{itemize}
   \item[(a)] $X$ is a \textit{smooth} quasi-projective scheme with an action of $G$,
   \item[(b)] $f\colon X \to \C$ is a $G$-invariant function,
   \item[(c)] the critical set of $f$ is contained in its zero locus.
 \end{itemize}
\end{Def}
Our definition is more restrictive than that of \cite[Section 2.1.1]{varagnolo2023non}, 
but this is sufficient for our purposes.
Note that $X$ has a $G$-equivariant ample line bundle \cite{knop1989local}.
A morphism $\phi\colon (X_2,f_2) \to (X_1,f_1)$ of $G$-equivariant LG-models is a $G$-equivariant morphism $\phi \colon X_2 \to X_1$
satisfying $f_1 \circ \phi =f_2$.

For a $G$-equivariant LG model $(X,f)$, let $\Coh_G(X,f)$ be the dg-category of \textit{$G$-equivariant coherent factorizations} of $f$ on $X$;
see \cite[Section 3]{ballard2014category}.
An object of $\Coh_G(X,f)$ is a sequence 
\[ \cE_1 \stackrel{\phi_1}{\longrightarrow} \cE_0 \stackrel{\phi_0}{\longrightarrow} \cE_1, 
\]
where $\cE_0,\cE_1 \in \Coh_G(X)$ and $\phi_0,\phi_1$ are $G$-equivariant morphisms satisfying $\phi_1\circ \phi_0 = f\, \id_{\cE_0}$ and
$\phi_0\circ \phi_1 = f\, \id_{\cE_1}$.
The \textit{(absolute) derived factorization category} $\DCoh_G(X,f)$ is the triangulated category defined by the Verdier quotient
\[ \DCoh_G(X,f) = H^0\bigl(\Coh_G(X,f)\bigr)/\mathit{Acyclic},
\]
where $H^0\bigl(\Coh_G(X,f)\bigr)$ is the homotopy category and $\mathit{Acyclic}$ denotes the thick subcategory of 
$H^0\bigl(\Coh_G(X,f)\bigr)$ generated by the totalizations of exact triples.
For a closed $G$-invariant subset $Z$ of $X$, let
\[ \Coh_G(X,f)_{Z}\subseteq \Coh_G(X,f)
\]
be the full dg-subcategory consisting of objects that are set-theoretically supported on $Z$; that is, 
$(\cE_0,\cE_1,\phi_0,\phi_1) \in \Coh_G(X,f)_{Z}$ if and only if $\cE_i|_{X\setminus Z} = 0$ ($i=0,1$).
Then define $\DCoh_G(X,f)_{Z}$ to be the Verdier quotient of the homotopy category $H^0\bigl(\Coh_G(X,f)_{Z}\bigr)$ by the thick subcategory of acyclic objects.
By \cite[Proposition 2.25]{hirano2017derived}, we have a fully faithful embedding
\begin{equation}\label{eq:embeddings}
 \DCoh_G(X,f)_{Z} \subseteq \DCoh_G(X,f).
\end{equation}

\begin{Rem}\normalfont
 Note that our notation differs from that of \cite{varagnolo2023non}, where $\Coh_G(X,f)_Z$ and $\DCoh_G(X,f)_Z$ denote the corresponding categories of objects
 that are \textit{category-theoretically supported} on $Z$,
 while $\Coh_G(X,f)_{\ul{Z}}$ and $\DCoh_G(X,f)_{\ul{Z}}$ denote the categories defined above.
 Since we work only with set-theoretic supports in this paper, we omit the underline for simplicity.
\end{Rem}
Let $\mathrm{Vect}_G(X)$ denote the category of $G$-equivariant vector bundles on $X$. 
For $\ga \in \Vect_G(X)$, tensoring with $\ga$ naturally defines an endofunctor on $\DCoh_G(X,f)_{Z}$.

Let $\phi\colon (X_2,f_2)\to (X_1,f_1)$ be a morphism of $G$-equivariant LG-models,
and $Z_1$ and $Z_2$ closed $G$-invariant subsets of $X_1$ and $X_2$, respectively. 
We list some functors below; for definitions,  see \cite{efimov2015coherent,hirano2017derived}.
If $\phi^{-1}(Z_1)\subseteq Z_2$, then we have 
a triangulated functor 
\[ L\phi^*\colon \DCoh_G(X_1,f_1)_{Z_1} \to \DCoh_G(X_2,f_2)_{Z_2}.
\]
If $\phi(Z_2) \subseteq Z_1$ and the restriction $\phi|_{Z_2} \colon Z_2 \to Z_1$ is proper, then we have 
a triangulated functor
\[ R\phi_* \colon \DCoh_G(X_2,f_2)_{Z_2} \to \DCoh_G(X_1,f_1)_{Z_1}.
\]
When $X_1=X_2=X$, we have 
a triangulated functor
\[ \otimes^L \colon \DCoh_G(X,f_1)_{Z_1} \otimes \DCoh_G(X,f_2)_{Z_2} \to \DCoh_G(X,f_1+f_2)_{Z_1\cap Z_2}.
\]

Let $(X,f)$ be a $G$-equivariant LG-model, $Y$ the zero locus of $f$ with the closed embedding 
$i\colon Y \hookrightarrow X$,  and $Z \subseteq Y$ a closed $G$-invariant subset.
Denote by $\DCohh{\rb}_G(Y)_Z$ the full subcategory of $\DCohh{\rb}_G(Y)$ consisting of complexes whose cohomology sheaves are set-theoretically supported on $Z$.
Then a triangulated functor 
\[ \gU \colon \DCohh{\rb}_G(Y)_Z \to \DCoh_G(X,f)_{Z}
\]
is defined by sending a complex $(\cE^{\bullet},d) \in \DCohh{\rb}_G(Y)_Z$ to the factorization
\[ \bigoplus_{m \in \Z} i_* \cE^{2m-1} \stackrel{d}{\longrightarrow} \bigoplus_{m \in \Z} i_* \cE^{2m} \stackrel{d}{\longrightarrow} \bigoplus_{m \in \Z} i_* \cE^{2m-1}.
\]
In the same way, a functor $\Upsilon\colon \DCohh{\rb}_G(Y) \to \DCoh_G(X,f)$ is also defined.

Let $\phi\colon (X_2,f_2) \to (X_1,f_1)$ be a morphism of $G$-equivariant LG-models.
For $i=1,2$, let $Y_i$ be the zero locus of $f_i$ and $Z_i \subseteq Y_i$ a closed $G$-invariant subset.
Assume that $f_i$ is locally nonzero at every point of $X_i$ for $i=1,2$.
By \cite[Lemma 2.2]{varagnolo2023non}, 
if $\phi(Z_2) \subseteq Z_1$ and $\phi$ is proper, there is an isomorphism of functors
\begin{equation}\label{eq:commutativity_of_UR}
 R\phi_* \circ \Upsilon \cong \Upsilon \circ R\phi_* \colon \DCohh{\rb}_G(Y_2)_{Z_2} \to \DCoh_G(X_1,f_1)_{Z_1}.
\end{equation}

Assume that $(X,f)$ is a $G$-equivariant LG model such that $G$ acts trivially on $X$.
Let $Z \subseteq X$ be a closed subset.
Since $G$ is assumed to be reductive, any $\cE=(\cE_0, \cE_1,\phi_0,\phi_1) \in \DCoh_G(X,f)_{Z}$ admits a natural decomposition
\begin{equation}\label{eq:isotypic_dec}
 \cE = \bigoplus_{\rho \in \mathrm{Irr}(G)} (\cE_1^{(\rho)} \stackrel{\phi_1}{\longrightarrow} \cE_0^{(\rho)} \stackrel{\phi_0}{\longrightarrow} \cE_1^{(\rho)}) \otimes \rho,
\end{equation}
where $G$ acts trivially on $\cE_i^{(\rho)}$ for $i=0,1$ and every $\rho$.


\subsection{Critical $K$-theory}\label{Subsection:critical_K-theory}

Given an abelian or triangulated category $\cC$, we denote by $K_0(\cC)$ its complexified Grothendieck group.
For a scheme $X$ with an action of $G$, set $K^G(X) = K_0\bigl(\Coh_G(X)\bigr)$.
Denote by $R_G$ the complexified representation ring of $G$.

Let $(X,f)$ be a $G$-equivariant LG-model, $Y$ the zero locus of $f$, and $Z \subseteq Y$ a closed $G$-invariant subset. 
For brevity, we write
\[ K_G(X,f) = K_0\bigl(\DCoh_G(X,f)\bigr) \ \ \ \text{and} \ \ \ K_G(X,f)_Z = K_0\bigl(\DCoh_G(X,f)_Z\bigr).
\]
These are called the \textit{critical $K$-groups}.
When $G$ is trivial, we omit $G$ from the notation.
The triangulated functors $L\phi^*$, $R\phi_*$, and $\otimes^L$ above induce the corresponding homomorphisms between critical $K$-groups, which we denote by the same symbols.
In particular, since $K_G(X,0) = K^G(X)$ (see \cite[Theorem 1.1]{saito2022note}), a homomorphism
\[ \otimes^L\colon K^G(X) \otimes K_G(X,f)_{Z} \to K_G(X,f)_{Z}
\]
is defined.
Under the natural identification $K^G(X) = K_0\bigl(\Vect_G(X)\bigr)$, this action agrees with the one defined by tensoring with a $G$-equivariant vector bundle.
Let $(X',f')$ be another $G$-equivariant LG model with a closed $G$-invariant subset $Z' \subseteq X'$, 
and $\phi\colon (X',f') \to (X,f)$ a morphism such that  $\phi(Z')\subseteq Z$ and 
$\phi|_{Z'}\colon Z' \to Z$ is proper.
Then it follows from the projection formula \cite[Proposition 5.6]{arkhipov2019braid} that
\begin{equation}\label{eq:projection_formula}
 R\phi_*(L\phi^* \ga  \otimes^L  \gb) = \ga \otimes^L R\phi_*\gb \ \ \ \text{for} \ \ga\in K^G(X),  \ \gb \in K_G(X',f')_{Z'}.
\end{equation}
The functors $\gU$ induce homomorphisms
\[ \gU \colon K^G(Z) \to K_G(X,f)_{Z} \ \ \ \text{and} \ \ \ \gU\colon K^G(Y) \to K_G(X,f),
\]
where we have used the natural isomorphism $K_0\bigl(\DCohh{\rb}_G(Y)_Z\bigr)\cong K^G(Z)$.
It follows from the definition of $\Upsilon$ that, for $\ga \in K^G(X)$, 
\begin{equation}\label{eq:commutativity}
 \ga \otimes^L \Upsilon( - ) \cong \Upsilon ( Li_Z^* \ga \otimes^L - ) \colon K^G(Z) \to K_G(X,f)_{Z},
\end{equation}
where $i_Z\colon Z \hookrightarrow X$ is the inclusion.

\begin{Lem}[{\cite[Lemma 2.4]{varagnolo2023non}}]\label{Lem:VV_surjectivity}
  Assume that $f$ is locally nonzero at every point of $X$. Then the homomorphisms $\gU\colon K^G(Z) \to K_G(X,f)_{Z}$ and $\gU\colon K^G(Y) \to K_G(X,f)$ are surjective.
\end{Lem}

The following assertion can be deduced from \cite[(2.7) and (2.12)]{varagnolo2023non}.

\begin{Lem}\label{Lem:some_for_critical}
 Let $\mathrm{crit}(f)$ denote the critical set of $f$. 
 If $Z \cap \mathrm{crit}(f) = \emptyset$, then we have $K_G(X,f)_Z = 0$.
\end{Lem}

In the case where $G$ acts trivially on $X$, 
it follows from \eqref{eq:isotypic_dec} that
\begin{equation}\label{eq:trivial_action}
 K_G(X,f)_{Z} = K(X,f)_{Z} \otimes R_G.
\end{equation}


\subsection{Critical convolution algebras}\label{Subsection:Critical_conv._alg.}

Let $(X,f)$ be a $G$-equivariant LG model.
In this subsection we assume that $f$ is locally nonzero at every point of $X$, and there exist an affine $G$-scheme $X_0$, a proper $G$-equivariant morphism $\pi \colon X \to X_0$, 
and a $G$-invariant function $f_0$ on $X_0$ satisfying $f=f_0\circ \pi$.
Let $Y\subseteq X$ and $Y_0 \subseteq X_0$ denote the zero loci of $f$ and $f_0$, respectively.
Choose a $G$-fixed point $x_0 \in Y_0$, and set
\[ Z= X \times_{X_0} X, \ \ \ L = \pi^{-1}(x_0) \subseteq X.
\]

First, recall that the usual convolution construction in $K$-theory endows $K^G(Z)$ with an $R_G$-algebra structure
and $K^G(L)$ and  $K^G(Y)$ with $K^G(Z)$-module structures; see \cite{CG97} or \cite[Section 8]{nakajima2001quiver}.

It was shown in \cite{varagnolo2023non} that a similar construction is also possible in critical $K$-theory, which we recall here.
Denote by $f^{(2)}$ the function on $X^{2}$ defined by $f^{(2)}(x_1,x_2) = f(x_1)-f(x_2)$.
For $i \in \{1,2\}$, let $p_i\colon X^2 \to X$ be the projection onto the $i$-th factor,
and for $i,j \in \{1,2,3\}$ with $i\neq  j$, let $p_{ij}\colon X^{3} \to X^{2}$ be the projection onto the $i$-th and $j$-th factors. 
Noting that 
\[ f^{(2)} \circ p_{12} + f^{(2)}\circ p_{23} = f^{(2)}\circ p_{13} \ \ \text{on $X^3$},
\]
we define the critical convolution product
\[ \star \colon K_G(X^2,f^{(2)})_{Z} \otimes K_G(X^2,f^{(2)})_{Z} \to K_G(X^2,f^{(2)})_{Z} 
\]
by 
\[ \cE \star \mathcal{F} = R(p_{13})_* \bigl(Lp_{12}^* \cE \otimes^L Lp_{23}^*\cF\bigr).
\]
Noting that $f\circ p_2 + f^{(2)} = f\circ p_1$, we also define 
\[ \star\colon K_G(X^2,f^{(2)})_{Z} \otimes K_G(X,f) \to K_G(X,f) \ \ \text{by} \ \ \cE \star \cF = R(p_1)_*\bigl(\cE \otimes^L Lp_2^*\cF\bigr).
\]
Similarly, we define $\star\colon K_G(X^2,f^{(2)})_{Z} \otimes K_G(X,f)_{L} \to K_G(X,f)_{L}$ by the same formula.

\begin{Thm}[{\cite[Proposition 2.5]{varagnolo2023non}}] \label{Thm:VV} \
 \begin{itemize}
  \item[{\normalfont(1)}] The product $\star$ endows $K_G(X^2,f^{(2)})_{Z}$ with an $R_G$-algebra structure, and $K_G(X,f)_{L}$ and $K_G(X,f)$ with $K_G(X^2,f^{(2)})_{Z}$-module structures. 
  \item[{\normalfont(2)}] The map $\gU\colon K^G(Z) \to K_G(X^2,f^{(2)})_{Z}$ is a surjective $R_G$-algebra homomorphism. 
  \item[{\normalfont(3)}] The maps $\gU\colon K^G(Y) \to K_G(X,f)$ and $\gU\colon K^G(L) \to K_G(X,f)_{L}$ are surjective $K^G(Z)$-module homomorphisms.
 \end{itemize}
\end{Thm}



\section{Quantum loop algebras and their modules}\label{Section:QLA}

\subsection{Definitions and basics}\label{Def}

Let $\fg$ be a complex simple Lie algebra with index set $I=\{1,\ldots,n\}$ and 
Cartan matrix $C=(c_{ij})_{i,j \in I}$. 
We assume that the indices are ordered as in \cite[Section 4.8]{MR1104219}.
Let $D=\mathrm{diag}(d_1,\ldots,d_n)$ be
the diagonal matrix such that $DC$ is symmetric, $d_i \in \Z_{\geq 1}$ for all $i \in I$, 
and the greatest common divisor of the $d_i$ is $1$.
Set 
\[ d_{\max} =\max\{d_i\mid i \in I\} \ \ \ \text{and} \ \ \ d_i^\vee = \frac{d_{\max}}{d_i} \ \ \text{for $i \in I$}.
\]
Define $B = (b_{ij})_{i,j \in I}$ by $B=DC$.
Let $\ga_i$ ($i \in I$) be the simple roots and $h_i$ ($i\in I$) the simple coroots.
Denote by $P$ the weight lattice, by $P^+$ the set of dominant integral weights,
by $Q$ the root lattice, and by $Q^+$ the set of nonnegative integer combinations of simple roots.
Let $\varpi_i \in P^+$ ($i \in I$) be the fundamental weights.

Let $q$ be an indeterminate, and set 
\[ [k]_q=\frac{q^k-q^{-k}}{q-q^{-1}}, \ \ \ [s]_{q}! = \prod_{r=1}^s [r]_{q}, \ \ \ \begin{bmatrix} s \\ t \end{bmatrix}_q = \frac{[s]_q!}{[s-t]_q![t]_q!}  
\]
for $k\in \Z$, $s,t \in \Z_{\geq 0}$ with $t \leq s$.
For $i \in I$, write $q_i = q^{d_i}$.
The quantum loop algebra $U_q(L\fg)$ is the $\C(q)$-algebra generated by
\[ x_{i,r}^{\pm} \ (i \in I, r \in \Z), \ \ \ \psi_{i,\pm m}^{\pm} \ (i \in I, m\in \Z_{\geq 0})
\]
with the following defining relations:
\begin{align}
 &\psi_{i,0}^+\psi_{i,0}^-=1, \ \ \ [\psi_i^{\pm} (u),\psi_j^{\pm}(v)] = [\psi_i^\pm(u),\psi_j^{\mp}(v)]=0, \label{def_rel1}\\
 (u-q_i^{\pm c_{ij}}&v)\psi_i^\gee(u)x_j^{\pm}(v) = (q_i^{\pm c_{ij}}u-v)x_j^{\pm}(v)\psi_i^\gee(u) \text{ for $\gee=+$ or $-$},\label{def_rel2}\\
 &(u-q_i^{\pm c_{ij}}v)x_i^{\pm}(u)x_j^{\pm}(v) = (q_i^{\pm c_{ij}}u-v)x_j^{\pm}(v)x_i^{\pm}(u),\label{def_rel3}\\
 & (q_i-q_i^{-1})[x_i^+(u),x_j^-(v)] = \gd_{ij} \gd(u/v)(\psi_i^+(u)-\psi_i^-(u)),\label{def_rel4}\\
 \sum_{\gs \in \mathfrak{S}_s}\! \sum_{r=0}^s (-1)^r&\! \begin{bmatrix} s \\ r \end{bmatrix}_{q_i}\!\! x_i^{\pm}(u_{\gs(1)})\cdots x_i^{\pm}(u_{\gs(r)})
   x_j^{\pm}(v)x_i^{\pm}(u_{\gs(r+1)})\cdots x_i^{\pm}(u_{\gs(s)})=0 \ \ (i\neq j)\label{def_rel5}, 
\end{align}
where $s=1-c_{ij}$ and $\mathfrak{S}_s$ denotes the symmetric group of $s$ letters.
Here $\gd(u)$, $\psi_i^{\pm}(u)$, and $x_{i}^{\pm}(u)$ are the generating functions defined by
\begin{align*}
 \gd(u)=\sum_{r\in \Z} u^r, \ \ \ \psi_i^{\pm}(u) = \sum_{m \in \Z_{\geq 0}}\psi_{i,\pm m}^\pm u^{\mp m}, \ \ \ x_i^{\pm }(u) = \sum_{r \in \Z} x_{i,r}^{\pm}u^{\mp r}.
\end{align*}
Set $(x_{i,r}^{\pm})^{[n]} = (x_{i,r}^{\pm})^n/[n]_{q_i}!$ for $i\in I$, $r \in \Z$ and $n \in \Z_{> 0}$, and let $h_{i,\pm m}$ ($i\in I, m \in \Z_{> 0}$) be the elements determined by
\begin{equation}\label{eq:him}
 \psi_i^{\pm} (u) =\psi_{i,0}^\pm \exp \Bigl(\pm (q_i-q_i^{-1})\sum_{m >0} h_{i,\pm m}u^{\mp m} \Bigr).
\end{equation}
Let $U_q(L\fh) \subseteq U_q(L\fg)$ be the $\C(q)$-subalgebra generated by $\psi_{i,\pm m}^{\pm}$ for $i \in I$ and $m \in \Z_{\geq 0}$,
and $U_q(\fg) \subseteq U_q(L\fg)$ the $\C(q)$-subalgebra generated by $\psi_{i,0}^{\pm}$ and $x_{i,0}^{\pm}$ for $i \in I$.

A $U_q(L\fg)$-module $V$ is said to be \textit{of type $1$} if it admits the weight space decomposition $V = \bigoplus_{\gl \in P} V_\gl$, where 
\[ V_\gl = \{ v \in V \mid \psi_{i,0}^{\pm} v = q_i^{\pm\langle h_i, \gl\rangle} v \ \ \ \text{for all} \ i \in I\}.
\]
We call the set $\{ \gl \in P \mid V_\gl \neq 0\}$ the \textit{$P$-weight set} of $V$.

Set $\mathcal{A}=\C[q,q^{-1}]$. We denote by $U_\cA(L\fg)$ the $\cA$-subalgebra of $U_q(L\fg)$ generated by
$\psi_{i,0}^\pm$ and $(x_{i,r}^\pm)^{[n]}$ for $i\in I$, $r \in \Z$ and $n \in \Z_{>0}$.
It is easy to check from the defining relations that $U_\cA(L\fg)$ contains $\psi_{i,\pm m}^{\pm}$ and $h_{i,\pm m}$ for all $i \in I$, $m >0$.
Throughout this paper, we fix $\zeta \in \C^\times$ that is not a root of unity.
Let $\C_\zeta$ denote the $1$-dimensional $\cA$-module on which $q$ acts by multiplication by $\zeta$, 
and define a $\C$-algebra $U_\zeta(L\fg)$ by 
\[ U_\zeta(L\fg) =U_\cA(L\fg) \otimes_\cA \C_\zeta.
\]
For simplicity, we will use the same symbols $x_{i,r}^{\pm}$, $\psi_{i,\pm m}^{\pm}$, etc., to denote the images 
under the map $U_\cA(L\fg) \to U_\zeta(L\fg)$.
Define the notion of  a $U_\zeta(L\fg)$-module of type $1$ and the $P$-weight set of a $U_\zeta(L\fg)$-module by replacing $q$ with $\zeta$ in the above definition.
In the rest of this paper, all $U_q(L\fg)$-modules and $U_\zeta(L\fg)$-modules are assumed to be of type $1$.


\subsection{$U_\zeta(L\fg)$-modules}\label{fdmod}

Let $\cP^+=(1+u\C[u])^I$ denote the abelian  monoid (under componentwise multiplication) of $I$-tuples of polynomials 
whose constant terms are $1$.
Let $\cP=\{f/g \mid f,g \in 1+u\C[u]\}^I$ be the group completion of $\cP^+$.
We write 
\[ \deg (f/g) =\deg f-\deg g\ \ \ \text{for $f,g \in 1+u\C[u]$,}
\] 
and define a map $\cl\colon \cP \to P$ by 
\[ \cl(\bfQ) = \sum_{i \in I} \deg(\bfQ_i) \varpi_i \ \ \ \text{for } \bfQ=\bigl(\bfQ_1(u),\ldots,\bfQ_n(u)\bigr) \in \cP.
\]
We say that $\bfQ \in \cP$ is \textit{dominant} if $\bfQ \in \cP^+$.
A vector $v$ of a $U_\zeta(L\fg)$-module $V$ is said to be an $\ell$-weight vector with $\ell$-weight 
$\bfQ =\bigl(\bfQ_1(u),\ldots,\bfQ_n(u)\bigr) \in \cP$ 
if there exists some $N \in \Z_{>0}$ such that
\[ (\psi_{i,\pm m}^{\pm} -\ggg_{i,\pm m}^{\pm})^Nv=0
\]
for all $i \in I$ and $m \in \Z_{\geq 0}$, where $\ggg_{i,\pm m}^{\pm}\in \C$ are determined by 
\[ \sum_{m=0}^\infty \ggg_{i,m}^+ u^{-m} = \zeta_i^{\deg \bfQ_i}\frac{\bfQ_i(\zeta_i^{-1}/u)}{\bfQ_i(\zeta_i/u)}=\sum_{m=0}^\infty \ggg_{i,-m}^- u^{m}.
\]
Here the left- and right-hand sides are the Laurent expansions of the middle term at $u=\infty$ and $u=0$ respectively, and we set $\zeta_i = \zeta^{d_i}$ for $i \in I$. 
Let $V_{\bfQ}$ denote the subspace of $V$ spanned by $\ell$-weight vectors with $\ell$-weight $\bfQ$.
We say that $V$ is an \textit{$\ell$-weight module} if it admits the $\ell$-weight space decomposition $V= \bigoplus_{\bfQ \in \cP} V_{\bfQ}$.
By \cite[Proposition 1]{MR1745260}, every finite-dimensional $U_\zeta(L\fg)$-module $V$ is $\ell$-weight.
For each $\bfP \in \cP^+$, there exists a unique (up to isomorphism) simple finite-dimensional $U_\zeta(L\fg)$-module 
$L(\bfP)$ such that
\[ \dim L(\bfP)_{\bfP} = 1 \ \ \ \text{and} \ \ \ x_{i,r}^+L(\bfP)_{\bfP}=0 \text{ for all $i\in I$, $r\in \Z$}.
\]
This gives a bijection from $\cP^+$ to the set of isomorphism classes of simple finite-dimensional $U_\zeta(L\fg)$-modules; see \cite{MR1357195}.

A finite-dimensional $U_\zeta(L\fg)$-module $V$ is called \textit{special} if 
\[ \{\bfQ \in \cP\mid V_\bfQ \neq 0\} \cap \cP^+= \{\bfP\}
\]
for some $\bfP \in \cP^+$ and $\dim V_\bfP = 1$.
The following lemma is a slight variant of the well-known fact that a finite-dimensional special module is simple; see \cite[Definition 10.1]{nakajima2004quiver}, \cite[Definition 2.10]{MR2254805}.

\begin{Lem}\label{Lem:elementary}
  Let $V$ be an $\ell$-weight $U_\zeta(L\fg)$-module satisfying
  \[ \sharp\{ \gl \in P \mid V_\gl \neq 0\} < \infty \ \ \ \text{and} \ \ \ \{\bfQ \in \cP \mid V_{\bfQ} \neq 0\} \cap \cP^+ = \{ \bfP\}
  \]
  for some $\bfP \in \cP^+$. Assume further that $\dim V_\bfP = 1$. Then $V \cong L(\bfP)$.
\end{Lem}

\begin{proof}
  There exists $\bfQ \in \cP$ such that $V_\bfQ \neq 0$ and $x_{i,r}^+V_{\bfQ} = 0$ for all $i \in I$ and $r \in \Z$.
  Since $V$ is integrable in the sense of \cite[Definition 4.1]{MR1850556},
  it follows from \cite[Proposition 4.3]{MR1850556} that $U_q(L\fh)v$ is finite-dimensional for any $v \in V_{\bfQ}$. 
   Thus we can choose a nonzero vector $v \in V_{\bfQ}$ that is 
   a simultaneous eigenvector for the action of $U_q(L\fh)$ and satisfies
   \[ x_{i,r}^+v=0 \ \ \ \text{and} \ \ \ (x_{i,r}^-)^N v = 0 \ \ \text{for all $i\in I, r \in \Z, N\gg 0$}.
   \] 
   Arguing as in the proof of \cite[Theorem 3.4]{MR1137064}, we obtain $\bfQ \in \cP^+$, which implies that $\bfQ = \bfP$.
   By \cite[Lemma 4.5]{MR1850556}, $V' = U_q(L\fg)v$ is finite-dimensional. 
   Since $V'$ is special, we have $V'\cong L(\bfP)$.
   Applying the same argument to $V/V'$, we see that $V/V'=0$. 
   Therefore, $V \cong L(\bfP)$ follows.
\end{proof}

For later use, we define elements $\bfY_{i,k}\in \cP^+$ and $\bfA_{i,k} \in \cP$ for $i \in I$ and $k\in \Z$ as follows:
\begin{align*}
 \bfY_{i,k} &= \bigl(\bfQ_1(u),\ldots,\bfQ_n(u)\bigr), \ \ \ \bfQ_j(u)= \begin{cases} 1-\zeta^ku & \text{if } j = i,\\
                                           1               & \text{if } j\neq i,
                        \end{cases} \\
 \bfA_{i,k}&= \bfY_{i,k+d_{i}}\bfY_{i,k-d_{i}} \prod_{j:\,c_{ji}<0} \prod_{r=0}^{-c_{ji}-1} \bfY^{-1}_{j,k+c_{ji}+1+2r} .
\end{align*}
Denote by $\cP_\Z$ the subgroup of $\cP$ generated by $\bfY_{i,k}$ ($i \in I, k \in \Z$), and set $\cP^+_\Z = \cP_\Z \cap \cP^+$.
The following lemma is proved by a straightforward calculation.

\begin{Lem}\label{Lem:ell_weights}
 For each $i \in I$, let $(k_{i1},\ldots,k_{ia_i})$ and $(l_{i1},\ldots,l_{ib_i})$ be sequences of integers, and set 
 \[ \bfQ=\prod_i \left(\prod_{r=1}^{a_i} \bfY_{i,k_{ir}} \prod_{s=1}^{b_i} \bfA_{i,l_{is}}^{-1}\right) \in \cP_\Z.
 \]
 If $V$ is an $\ell$-weight $U_\zeta(L\fg)$-module such that $V_{\bfQ} \neq 0$, 
 then $\psi_{i,0}^{\pm}$ $(i \in I)$ acts on $V_{\bfQ}$ by multiplication by  $\zeta_i^{\pm(a_i -\sum_j c_{ij}b_j)}$.
 Moreover, for $i \in I$, $m \in \Z\setminus \{0\}$ and $v \in V_{\bfQ}$, we have $(h_{i, m} - \gee_{i, m})^{N}v= 0$ for a sufficiently large integer $N$,
 where
 \[ \gee_{i, m} = \frac{[m]_{\zeta_i}}{m}\left(\sum_{r=1}^{a_i} \zeta^{ mk_{ir}} - \sum_{j \in I}[c_{ij}]_{\zeta_i^m}
     \sum_{s=1}^{b_j}\zeta^{ml_{js}}\right).
 \]
\end{Lem}

\section{Triple quiver varieties and their graded versions}

\subsection{Triple quiver varieties}

Fix a subset $O \subseteq I \times I$ such that 
\[ c_{ij} <0 \text{ if and only if } (i,j) \in O \text{ or } (j,i) \in O, \ \ \text{and} \ \ (i,j) \in O \text{ implies } (j,i) \notin O
\]
for $i,j \in I$.
We call $O$ an \textit{orientation}.
Set 
\[ O^* = \{(i,j) \in I \times I \mid (j,i)\in O\}, \ \ \ \text{and} \ \ \  \ol{O}=O \sqcup O^*.
\]
For $i,j \in I$, define $o_{ij} \in \{0,\pm 1\}$ by
\[ o_{ij} = 1  \ \ \text{if $(i,j) \in O$}, \ \ \ o_{ij} = -1 \ \ \text{if $(i,j) \in O^*$}, \ \ \ \text{and} \ \ \ o_{ij} = 0 \ \ \text{otherwise}.
\]
Let $I'=\{i' \mid i\in I\}$ be a copy of $I$. 
Let $\wti{Q}_f$ be the \textit{framed triple quiver} associated with $C$ whose vertex set is $(\wti{Q}_f)_0 = I \sqcup I'$ and whose arrow set is
\begin{align*}
  (\wti{Q}_f)_1= \{ \ga_{ji} \colon i \to j \mid (i,j) \in \ol{O}\} &\sqcup \{\gee_i \colon i\to i \mid i \in I\}\\
   &\sqcup \{ a_i \colon i \to i' \mid i \in I\}\sqcup \{a_i^* \colon i' \to i\mid i \in I\}.
\end{align*}
For example, if $\fg$ is of type $A_3$, $B_3$, or $C_3$, $\wti{Q}_f$ is as follows: 
\[
\xymatrix{
  1 \ar^{\gee_1}@(ul,ur)[] \ar@<0.6ex>[r]^{\ga_{21}} \ar@<0.6ex>[d]^{a_1}& 2 \ar^{\gee_2}@(ul,ur)[] \ar@<0.6ex>[l]^{\ga_{12} } 
  \ar@<0.6ex>[d]^{a_2}\ar@<0.6ex>[r]^{\ga_{32}} & 3 \ar^{\gee_3}@(ul,ur)[] \ar@<0.6ex>[l]^{\ga_{23}}\ar@<0.6ex>[d]^{a_3}\\
  1' \ar@<0.6ex>[u]^{a_1^*}  & 2' \ar@<0.6ex>[u]^{a_2^*}& 3'\ar@<0.6ex>[u]^{a_3^*}
}
\]
We define a map $\deg\colon (\wti{Q}_f)_1 \to \Z^2$ by 
\begin{equation}\label{eq:bigrading}
 \deg(\ga_{ji}) = (b_{ij},-1), \ \ \ \deg(a_i) = \deg(a_i^*) = (-d_i,-1), \ \ \text{and} \ \ \deg(\gee_i) =(2d_i,0).
\end{equation}
This defines a bigrading on the path algebra $\C\wti{Q}_f$. 
For $r=1,2$, denote by $\deg_r\colon (\wti{Q}_f)_1 \to \Z$ the $r$-th component of $\deg$.
For $i \in I\sqcup I'$,  denote by $e_i$ the trivial path at $i$.
Define subquivers $Q$, $\ol{Q}$ and $\wti{Q}$ of $\wti{Q}_f$ by
\begin{align*} 
  Q_0 &= \ol{Q}_0 = \wti{Q}_0 = I, \ \ \ \text{and}\\
  Q_1= \{\ga_{ji} \mid (i,j) \in O\}, \ \ \ &\ol{Q}_1 = \{\ga_{ji} \mid (i,j) \in \ol{O}\}, \ \ \ \wti{Q}_1= \ol{Q}_1 \sqcup \{\gee_i\mid i \in I\}.
\end{align*}

Let $\bVI$ denote the category of finite-dimensional $I$-graded vector spaces.
Given $V=\bigoplus_{i \in I} V_i \in \bVI$ and $W=\bigoplus_{i \in I} W_i \in \bVI$,
let $\wti{\mathbf{M}}(V,W)$ be the representation variety of $\wti{Q}_f$ defined by
\[ \wti{\mathbf{M}}(V,W) = \prod_{h \in (\wti{Q}_f)_1} \Hom(V_{s(h)} ,V_{t(h)}),
\]
where $s(h)$ and $t(h)$ denote the source and target of $h$, respectively, and we set $V_{i'}=W_i$ ($i \in I$)
(this convention will be used repeatedly in the sequel).
For an element $x \in \wti{\bM}(V,W)$ and an arrow $h \in (\wti{Q}_f)_1$, denote by $h(x)$ the component of $x$ in $\Hom(V_{s(h)},V_{t(h)})$.
Set $p(x) = h_q(x)\cdots h_1(x) \in \Hom(V_{s(h_1)},V_{t(h_q)})$ for a path $p=h_q\cdots h_1$ in $\wti{Q}_f$, with the convention $e_i(x) = \id_{V_i}$ for $i \in I \sqcup I'$.
Extending this definition linearly, we will frequently regard an element $R \in \C\wti{Q}_f$ as a regular map
\[ R\colon \wti{\bM}(V,W) \to \End(V \oplus W), \ \ \ x \mapsto R(x),
\]
where each $\Hom(V_i,V_j)$ ($i,j \in I\sqcup I'$) is naturally regarded as a subspace of $\End(V\oplus W)$.
For $x \in \wti{\bM}(V,W)$, an $I \sqcup I'$-graded subspace $V'$ of $V \oplus W$ is said to be a subrepresentation of $x$ if $V'$ is invariant under $h(x)$ for every arrow $h$ of $\wti{Q}_f$.
We say that $x$ is \textit{stable} if there does not exist a nonzero subrepresentation of $x$ contained in $V$.
Set
\[  \wti{\bM}(V,W)_{\mathrm{s}} = \{ x \in \wti{\bM}(V,W) \mid \text{$x$ is stable}\}.
\]
Let $G_V = \prod_i GL(V_i)$, which acts on $\wti{\bM}(V,W)$ by conjugation.
For $x \in \wti{\bM}(V,W)$, we denote by $\ul{x}$ its $G_V$-orbit.
The action of $G_V$ on $\wti{\bM}(V,W)_{\rs}$ is free; see \cite[Section 3]{nakajima1998quiver}.
We define the geometric quotient and the affine categorical quotient:
\[ \wti{\fM}(V,W) = \wti{\bM}(V,W)_\rs/ G_{V}, \ \ \ \wti{\fM}_0(V,W) = \wti{\bM}(V,W)/\!/G_V.
\]
By definition, $\wti{\fM}_0(V,W) = \operatorname{Spec} \mathcal{O}\bigl(\wti{\bM}(V,W)\bigr)^{G_V}$, where $\mathcal{O}\bigl(\wti{\bM}(V,W)\bigr)$ denotes the coordinate ring.
As in \cite{nakajima1998quiver}, one sees that $\wti{\fM}(V,W)$ is smooth and that there is a natural projective morphism
\[ \wti{\pi} \colon \wti{\fM}(V,W) \to \wti{\fM}_0(V,W).
\]
Define a map $\underline{\dim}\colon \mathrm{Ob}(\bVI) \to \Z_{\geq 0}^I$ by 
\[ \ul{\dim}\, V = \sum_{i \in I} (\dim V_i) \gd_i,
\]
where $\{\gd_i\mid i\in I\}$ is the standard basis of $\Z^I$. 
For notational convenience,  we also write
$\wti{\fM}(\bv,W)$ for $\wti{\fM}(V,W)$ and $\wti{\fM}_0(\bv,W)$ for $\wti{\fM}_0(V,W)$ when $\ul{\dim}\,V=\bv$.
Set
\begin{equation}\label{eq:M(W)}
 \wti{\fM}(W) =\bigsqcup_{\bv \in \Z_{\geq 0}^I} \wti{\fM}(\bv,W), \ \ \ \wti{\fM}_0(W) = \bigcup_{\bv \in \Z_{\geq 0}^I} \wti{\fM}_0(\bv,W).
\end{equation}
The second colimit is obtained by extending representations by zero on a complementary subspace; see \cite[Section 2.5]{nakajima2001quiver}.
We also denote by $\wti{\pi}$ the map $\wti{\fM}(W) \to \wti{\fM}_0(W)$.
Let $0 \in \wti{\fM}_0(W)$ be the unique point of $\wti{\fM}_0(0,W)$, 
and set $\wti{\fL}(W) = \wti{\pi}^{-1}(0) \subseteq \wti{\fM}(W)$.
For $V \in \bVI$ with $\ul{\dim}\,V = \bv$, set 
\[ \wti{\fL}(V,W)= \wti{\fL}(\bv,W) = \wti{\fL}(W) \cap \wti{\fM}(V,W).
\]

We say that $x \in \wti{\bM}(V,W)$ is \textit{nilpotent} if there exists $N \in \Z_{>0}$ such that $p(x)=0$ for every path $p$ in $\wti{Q}_f$ of length greater than $N$.

\begin{Lem}[{\cite[Lemma 3.2]{varagnolo2023non}}]\label{Lem:identif_of_L}
  We have 
  \[ \wti{\fL}(V,W) = \{x \in \wti{\bM}(V,W)_{\rs} \mid a_i^*(x)=0 \ \text{for all $i \in I$}, \ \text{$x$ is nilpotent}\}/G_V.
  \]
\end{Lem}

Set $G_W = \prod_{i \in I} GL(W_i)$.
We define an action of the group $G_W \times \C^\times$ on $\wti{\bM}(V,W)$ by letting $G_W$ act naturally,
and letting $z \in \C^\times$ act by 
\[ h(z\cdot x) = z^{-\deg_1(h)}h(x) \ \ \ \text{for $x \in \wti{\bM}(V,W)$ and $h \in \bigl(\wti{Q}_f\bigr)_1$}.
\]
Since this action commutes with the action of $G_V$ and preserves the stable locus, it induces $G_W \times \C^\times$-actions on $\wti{\fM}(W)$ and $\wti{\fM}_0(W)$.


\subsection{Graded triple quiver varieties}\label{subsection:Graded_QV}

Let $\wti{Q}^{\bullet}_f$ be the quiver whose vertex set and arrow set are as follows:
\[ (\wti{Q}^\bullet_f)_0 = (I\sqcup I') \times\Z, \ \ \ (\wti{Q}_f^\bullet)_1 = (\wti{Q}_f)_1 \times \Z.
\]
The source and target of $(\gb,k) \in (\wti{Q}_f^\bullet)_1$ are given by
\[  s(\gb,k) = \bigl(s(\gb),k\bigr) \ \ \text{and} \ \ t(\gb,k) = \bigl(t(\gb), k+\deg_1(\gb)\bigr),
\]
respectively.
For example, a connected component of $\wti{Q}_f^\bullet$ in each of type $A_3$ and $B_2$ is depicted as follows:
\[ \raisebox{-8pt}{$(A_3)$} {\scriptsize
\xymatrix@C=2pt@R=7pt{
  \raisebox{-12pt}{$\vdots$}    & \raisebox{-12pt}{$\vdots$}       &                                                     &                                                          &\raisebox{-12pt}{$\vdots$}                                        \\
  (1,0)\ar[dr]  \ar[drr]             & (2',0) \ar[dr]                          &                                                     &                                                          & (3,0) \ar[dll] \ar[dl]                                                 \\
                                           & (1',-1) \ar[dl]                         & (2,-1) \ar[dll] \ar[drr]  \ar[dl] \ar[uu] &  (3',-1) \ar[dr]                                     &                                                                             \\
  (1,-2)\ar[uu] \ar[dr] \ar[drr]   & (2',-2) \ar[dr]                         &                                                     &                                                          &  (3,-2)  \ar[uu] \ar[dl]  \ar[dll]                                           \\
                                           & (1',-3) \ar[dl]                         & (2,-3) \ar[dll] \ar[drr]  \ar[dl] \ar[uu] &  (3',-3) \ar[dr]                                     &                                                                            \\
   (1,-4)\ar[uu]                       & (2',-4)                                  &                                                     &                                                          &  (3,-4)  \ar[uu]                                                      \\
    \raisebox{15pt}{$\vdots$}    & \raisebox{15pt}{$\vdots$}        &     \ar@{}[uu]^(.15){}="a"^(.95){}="b" \ar "a";"b"                                            &                                                          & \raisebox{15pt}{$\vdots$}
}} \ \ \ 
 \raisebox{-8pt}{$(B_2)$} \hspace{-20pt} {\scriptsize
\xymatrix@C=0pt@R=7pt{
                                         &                                             & \raisebox{-12pt}{$\vdots$}                &  \ \ \ \ \ \ \  \raisebox{-12pt}{$\vdots$}                            &    \raisebox{-12pt}{$\vdots$}             \\
  (1,-1) \ar[ddr] \ar[ddrr]       &                                             & (2,-1) \ar[dr]    \ar@/^5pt/[ddrr]      &  \ \ \ \ \ \ \  (1',-1) \ar[ddr]<6pt>                                     &                                                    \\
                                          &                                             &                                                     &  (2',-2) \ \ \ \ \ \ \ \ar[dl]                                     &                                                                            \\
                                           & (1',-3) \ \ \ \ \ \ \   \ar[ddl]<-6pt>              & (2,-3) \ar@/_5pt/[ddll]   \ar[dl] \ar[uu] &                                                          & (1,-3)  \ar[ddll] \ar[ddl]  \ar@{-}[uu(1.1)]                \\
                                          & \ \ \ \ \ \ \  (2',-4) \ar[dr]                          &                                                     &                                                          &                                                    \\
  (1,-5) \ar[uuuu]                      &                                          & (2,-5) \ar[uu]                                 &  (1',-5)                                                 &     \ar[uu]                                               \\
    \raisebox{15pt}{$\vdots$}    &                                             &   \raisebox{15pt}{$\vdots$}                &   \raisebox{15pt}{$\vdots$}                 &   \raisebox{15pt}{$\vdots$}         
}}   
\]
Define $\deg\colon (\wti{Q}^\bullet_f)_1 \to \Z^2$ by $\deg(\gb,k) = \deg(\gb)$ for $(\gb,k) \in (\wti{Q}^\bullet_f)_1$.
For $r=1,2$, let $\deg_r\colon (\wti{Q}^\bullet_f)_1 \to \Z$ denote its $r$-th component.
Set $I^\bullet = I \times \Z$. 
Denote by $\wti{Q}^\bullet$ the full subquiver of $\wti{Q}_f^\bullet$ whose vertex set is $I^\bullet$.

Let $\bVI^\bullet$ be the category of $I^\bullet$-graded vector spaces with finite total dimension.
For $V, W \in \bVI^\bullet$ with $V = \bigoplus_{(i,k) \in I^\bullet} V_{i,k}$ and $W=\bigoplus_{(i,k) \in I^\bullet} W_{i,k}$,
let 
\[ \wti{\bM}^\bullet(V,W) = \prod_{\ga \in (\wti{Q}_f^\bullet)_1} \Hom(V_{s(\ga)},V_{t(\ga)})
\]
be the representation variety of $\wti{Q}^\bullet_f$, where we set $V_{i',k} = W_{i,k}$. 
As above, we say that $x \in \wti{\bM}^\bullet(V,W)$ is stable if there is no nonzero subrepresentation of $x$ contained in $V$. 
Let $\wti{\bM}^\bullet(V,W)_{\rs}$ be the subset consisting of stable elements.
Denote by $\Z_{\geq 0}^{I,\bullet}$ the set of families $(\bv_{i,k})_{(i,k) \in I^\bullet}$ of nonnegative integers such that $\bv_{i,k}=0$ for all but finitely many $(i,k)$,
and define a map $\underline{\dim}\colon  \mathrm{Ob}(\bVI^\bullet) \to \Z_{\geq 0}^{I,\bullet}$ in the obvious way.
For $V \in \bVI^\bullet$ with $\ul{\dim}\, V = \bv$, set
\begin{align*}
 \wti{\fM}^\bullet(V,W)&=\wti{\fM}^\bullet(\bv,W) = \wti{\bM}^\bullet(V,W)_{\rs} / G_V^\bullet,\\
 \wti{\fM}^\bullet_0(V,W)&=\wti{\fM}_0^\bullet(\bv,W)= \wti{\bM}^\bullet(V,W)/\!/ G_V^\bullet,
\end{align*}
where $G_V^\bullet = \prod_{(i,k) \in I^\bullet} GL(V_{i,k})$.
Set
\[ \wti{\fM}^\bullet(W) = \bigsqcup_{\bv \in \Z_{\geq 0}^{I,\bullet}} \wti{\fM}^\bullet(\bv,W), \ \ \ \wti{\fM}^\bullet_0(W) = \bigcup_{\bv \in \Z_{\geq 0}^{I,\bullet}} \wti{\fM}^\bullet_0(\bv,W)
\]
similarly as (\ref{eq:M(W)}).
As above, we denote by $\ul{x}$ the $G_V^\bullet$-orbit of $x \in \wti{\bM}^\bullet(V,W)$.

The variety $\wti{\fM}^\bullet(W)$ can be identified with a fixed point locus of a torus action on $\wti{\fM}(W)$ as follows. 
Let $\gs \colon \C^\times \to G_W$ be the cocharacter defined by
\[ \gs(z) = \bigoplus_{(i,k) \in I^\bullet} z^k\,\id_{W_{i,k}},
\]
and define
\[ a\colon \C^\times \to G_W \times  \C^\times \ \ \text{by} \ \  a(z) = (\gs(z),z) \ \text{ for $z \in \C^\times$}.
\]
Set $A=a(\C^\times) \subseteq G_W \times \C^\times$.
The $G_V$-orbit $\ul{x}$ of an element $x \in \wti{\bM}(V,W)_{\rs}$ is fixed by $A$ if and only if there is a cocharacter $\rho\colon \C^\times \to G_V$ such that 
\[ a(z) \cdot x = \rho^{-1}(z)\cdot x \ \ \ \text{for } z \in \C^\times.
\]
Since the stabilizer of $x$ in $G_V$ is trivial, $\rho$ is uniquely determined.
For $(i,k) \in I^\bullet$, let $V_{i,k}$ be the weight $k$ subspace of $V_i$ with respect to the action of $\rho$.
It follows from the definition of $G_W \times \C^\times$-action that, for each arrow $h$, $h(x)$ maps $V_{s(h),k}$ into $V_{t(h),k+\deg_1(h)}$.
Hence we have the following.

\begin{Lem}[{\cite[Lemma 3.1]{varagnolo2023non}}] \label{Lem:fixed}
 The natural map $\wti{\fM}^\bullet(W) \to \wti{\fM}(W)$ identifies $\wti{\fM}^\bullet(W)$ with 
 the $A$-fixed point locus $\wti{\fM}(W)^A$.
\end{Lem}


\section{Realization of simple modules via critical $K$-theory}

\subsection{Quiver varieties and quantum loop algebras}

We begin by introducing the setup used throughout this section.
Let  $i_0,\ldots,i_p$ be a sequence of elements of $I$, and $\ul{R} = (R_1,\ldots,R_p)$ a sequence of elements of $\C\wti{Q}$.
For all $1\leq k \leq p$, assume that $R_k \in e_{i_{k}} \C\wti{Q} e_{i_{k-1}}$ 
and that $R_k$ is homogeneous with respect to the bigrading \eqref{eq:bigrading}.
We allow some of the $R_k$ to be zero.
\textit{For the rest of this section, we further assume that $\ul{R}$ satisfies the following condition}:\\[8pt]
\noindent
\begin{minipage}[c]{0.1\textwidth}
  (C1)
\end{minipage}%
\begin{minipage}[c]{0.88\textwidth}
 For each $k$, any path that appears with nonzero coefficient in $R_k$ is either a trivial path or a concatenation of paths of the form
 \[ \ga_{ji} \gee_i^{a} \ \ \ \text{for some $(i,j) \in \ol{O}$ with $0\leq a < -c_{ij}$}.
 \]
\end{minipage}\ \\

\begin{Rem}\normalfont
 This rather technical condition is needed for the proof of Lemma \ref{Lem:locally_nilp} below,
 although the author does not know whether there exists $\ul{R}$ for which the assertion of the lemma fails.
 Note that (C1) is automatically satisfied if all $R_k$ belong to $\C\ol{Q}$.
 In the simply laced  case, the converse also holds.
\end{Rem}




Define $\bw = (\bw_i)_{i \in I} \in \Z_{\geq 0}^I$ by 
\[ \bw_i  = \sharp\{ k \mid i_k=i, \ 0\leq k \leq p\} \ \ \ \text{for $i \in I$},
\]
and let $W \in \bVI$ be such that $\ul{\dim}\, W = \bw$. 
Choose a basis $\{w_0,\ldots,w_p\}$ of $W$ so that $w_k \in W_{i_k}$ for all $0 \leq k\leq p$.
Fix an arbitrary integer $D_{0}$, and define integers $D_{k}$ for $1\leq k \leq p$ by  
\begin{equation}\label{eq:bigrading_on_w}
  D_{k}= D_{0} + \sum_{r=1}^k \bigl(\deg_1(R_r) - d_{i_{r-1}}-d_{i_r}\bigr).
\end{equation}
Here and below, if $R_r=0$, we assign an arbitrary but fixed integer to $\deg_1(R_r)$.
Let $\gs \colon \C^\times \to G_W$ be the cocharacter defined by 
\begin{equation}\label{eq:sigma}
 \gs(z)w_k = z^{D_{k}} w_k \ \ \ \text{for $z \in \C^\times$ and $0\leq k \leq p$}.
\end{equation}
Set $a = (\gs, \id) \colon \C^\times \to G_W \times \C^\times$, and write $A = a(\C^\times)$.
Recall that, for $V \in \bVI$, the action of $A$ on $\wti{\bM}(V,W)$ is given by
 \begin{equation*}
  a(z)\cdot  x = \gs(z)\cdot \bigl(z^{-\deg_1(h)}h(x)\bigr)_{h\in (\wti{Q}_f)_1} \ \ \ 
  \text{for $z \in \C^\times$, $x \in \wti{\bM}(V,W)$}.
 \end{equation*}

We define another $\C^\times$-action on $\wti{\bM}(V,W)$, denoted by $\diamond$, as follows.
Let $\tau\colon \C^\times \to G_W$ be the cocharacter defined by
\[ \tau(z) w_k = z^{r_k} w_k, \ \ \ r_k = \sum_{r=1}^k \deg_2(R_r) \ \ \ \text{for $z \in \C^\times$, $0 \leq k \leq p$}.
\]
Here and below, we set $\deg_2(R_r)=0$ if $R_r=0$; compare with the convention for $\deg_1(R_r)$.
We then define the action $\diamond$ by
 \begin{equation}\label{eq:diamond}
  z\diamond x = \tau(z)\cdot \bigl(z^{-\deg_2(h)}h(x)\bigr)_{h\in (\wti{Q}_f)_1} \ \ \ \text{for $z \in \C^\times$, $x \in \wti{\bM}(V,W)$}.
 \end{equation}
 This induces a $\C^\times$-action, also denoted by $\diamond$, on $\wti{\fM}(W)$ and $\wti{\fM}_0(W)$.

For each $1\leq k \leq p$, let $\ggg_k \in \End (W)$ denote the endomorphism defined by
\[ \ggg_k(w_\ell) = \begin{cases} w_{k-1} & \text{if $\ell=k$},\\
                                         0      & \text{otherwise},
                      \end{cases} \ \ \ \text{for } 0 \leq \ell \leq p.
\]
Define a function $f_{\ul{R},V}' \colon \wti{\bM}(V,W) \to \C$ by
\[ f'_{\ul{R},V} = \Tr_{V\oplus W} \circ \left( \sum_{(i,j) \in \ol{O}} o_{ij}\gee_i^{-c_{ij}}\ga_{ij}\ga_{ji} + \sum_{i \in I}\gee_ia_i^*a_i - \sum_{k=1}^p \ggg_{k} a_{i_{k}}R_k a^*_{i_{k-1}}\right).
\]
We easily check that $f'_{\ul{R},V}$ is $A$-invariant,
and
\begin{equation}\label{eq:diamond_and_f}
 f_{\ul{R},V}' (z\diamond x) = z^2 f'_{\ul{R},V}( x) \ \ \ \text{for $z \in \C^\times$, $x \in \wti{\bM}(V,W)$}.
\end{equation} 
For each $V$, the function $f_{\ul{R},V}'$ is $G_V$-invariant.
Hence these functions descend to functions $f_{\ul{R}}$ on $\wti{\fM}(W)$ and $f_{\ul{R}}^0$ on $\wti{\fM}_0(W)$.
We have $f_{\ul{R}} = f_{\ul{R}}^0 \circ \wti{\pi}$.

\begin{Rem}\label{Rem:special_choice}\normalfont
 The functions $\tilde{f}_\ggg$ in \cite[Section 4.1]{varagnolo2023non} are recovered from our $f_{\ul{R}}$ by taking each $R_k$ to be either $0$ or $e_{i_k}$.  
\end{Rem}

The following lemma assures that $(\wti{\fM}(W), f_{\ul{R}})$ is an $A$-equivariant LG model.
\begin{Lem}\label{Lem:Containment}
 The critical set $\crit(f_{\ul{R}})$ in $\wti{\fM}(W)$ is contained in the zero locus of $f_{\ul{R}}$.
\end{Lem}

\begin{proof}
Assume that $\ul{x} \in \crit(f_{\ul{R}})$, and let $E$ be the vector field on  $\wti{\fM}(W)$ induced by the action $\diamond$.
 Then it follows from \eqref{eq:diamond_and_f} that
 \[ 0 = \langle (\partial f_{\ul{R}})_{\ul{x}}, E_{\ul{x}}\rangle = 2f_{\ul{R}}(\ul{x}).
 \]
 This completes the proof.
\end{proof}

The proof of the following lemma is straightforward.

\begin{Lem}\label{Lem:defining_eq}
  The critical set $\crit(f_{\ul{R},V}')$ in $\wti{\bM}(V,W)$ is given by the following equations:
  \begin{align*}
    & o_{ij}(\gee_i^{-c_{ij}}\ga_{ij}-\ga_{ij}\gee_j^{-c_{ji}}) - \sum_{k=1}^p \partial_{\ga_{ji}}(\ggg_{k} a_{i_{k}}R_k a^*_{i_{k-1}})=0 \ \ \ \bigl((i,j)\in \ol{O}\bigr),\\
  &\sum_{j:\, c_{ij}<0} \sum_{r=0}^{-c_{ij}-1} o_{ij}\gee_i^{-c_{ij}-1-r}\ga_{ij}\ga_{ji}\gee_i^r + a_i^*a_i - \sum_{k=1}^p \partial_{\gee_i}(\ggg_{k} a_{i_{k}}R_k a^*_{i_{k-1}})
   =0 \ \ \ (i\in I),\\
  &a_i\gee_i -\sum_{k:\,i_{k-1}=i}\ggg_ka_{i_{k}}R_k=0 \ \ \ (i \in I), \ \ \ \ \  \gee_ia_i^* - \sum_{k:\,i_{k}=i} R_ka_{i_{k-1}}^*\ggg_k=0 \ \ \ (i \in I).
  \end{align*}
  Here $\partial_{h}(\ggg_{k} a_{i_{k}}R_k a^*_{i_{k-1}})$ for $h \in \wti{Q}_1$ is defined as follows: if $R_k$ is a path given by $R_k = h_{q}\cdots h_1$, then 
  \[ \partial_{h}(\ggg_{k} a_{i_{k}}R_k a^*_{i_{k-1}}) = \sum_{r:\,h_r=h} h_{r-1}\cdots h_1a^*_{i_{k-1}}\ggg_ka_{i_{k}}h_q\cdots h_{r+1}.
  \]
  For general $R_k$, we extend this linearly.
\end{Lem}

\begin{Lem}\label{Lem:locally_nilp}
 For any $\bv \in \Z_{\geq 0}^I$ and $i \in I$, we have
 \[ \crit(f_{\ul{R}}) \cap \wti{\fM}(\bv+N\gd_i,W) = \emptyset \ \ \ \text{if} \ N\gg 0. 
 \]
\end{Lem}

\begin{proof}
 Let $V \in \bVI$ and $x \in \crit(f_{\ul{R},V}') \subseteq \wti{\bM}(V,W)$. 
 Throughout this proof, for $R \in \C\wti{Q}_f$, we write simply $R$ for $R(x)$.
  Define a subspace $V_i'$ of $V_i$ by
 \[ V_i' = \Big(\bigcap_{\begin{smallmatrix} j:\,c_{ij}<0 \\ 0 \leq a < -c_{ij}\end{smallmatrix}} 
    \Ker (\ga_{ji}\gee_i^{a})\Big)\cap \Ker a_i.
 \]   
 We prove that $V_i'$ is a subrepresentation of $x$, and for that it suffices to show that $V_i'$ is invariant under $\gee_i$.
 For $j \in I$ such that $c_{ij}<0$, it follows from Lemma \ref{Lem:defining_eq} that
 \[ \ga_{ji}\gee_i^{-c_{ij}} V_i' = \Big(\gee_j^{-c_{ji}}\ga_{ji} + o_{ij} \sum_k \partial_{\ga_{ij}}(\ggg_ka_{i_{k}}R_ka_{i_{k-1}}^*)
     \Big) V_i' ,
 \]
 and the right-hand side vanishes by (C1).  
 Moreover, we have
 \[ a_i \gee_i V_i' = \sum_k \ggg_k a_{i_{k}}R_k V_i' = 0
 \]
 by Lemma \ref{Lem:defining_eq} and (C1). Hence $V_i'$ is $\gee_i$-invariant, as required.
 Therefore, $x \in \crit(f_{\ul{R},V}')$ is not stable whenever $V_i' \neq 0$.
 Since $V_i' \neq 0$ for any $x \in \wti{\bM}(V,W)$ if 
 \[ \dim V_i > -\sum_{j:\,c_{ij}<0} c_{ij} \dim V_j + \dim W_i,
 \]
 this proves the lemma. 
\end{proof}

Recall that $\cA=\C[q,q^{-1}]$.
In the sequel, we identify the complexified representation ring $R_A$ with $\cA$ by identifying the class of the $1$-dimensional representation 
$A \subseteq G_W \times \C^\times \stackrel{p}{\to} \C^\times$,
where $p$ is the projection, with $q$.

For $\bv_1,\bv_2 \in \Z_{\geq 0}^I$, define the Steinberg variety
\[ \wti{\mathcal{Z}}(\bv_1,\bv_2,W) = \wti{\fM}(\bv_1,W)\times_{\wti{\fM}_0(W)}\wti{\fM}(\bv_2,W),
\]
and  set $\wti{\cZ}(W) = \bigsqcup_{\bv_1,\bv_2 \in \Z_{\geq 0}^I} \wti{\cZ}(\bv_1,\bv_2,W)$.
As in Subsection \ref{Subsection:Critical_conv._alg.}, define the function $f_{\ul{R}}^{(2)}$ on $\wti{\fM}(W)^2$.
By convention, we denote by $K_A\bigl(\wti{\fM}(W)^2,f_{\ul{R}}^{(2)}\bigr)_{\wti{\cZ}(W)}$  the subspace of 
\[ \prod_{\bv_1,\bv_2} K_A\bigl(\wti{\fM}(\bv_1,W) \times \wti{\fM}(\bv_2,W),f_{\ul{R}}^{(2)}\bigr)_{\wti{\cZ}(\bv_1,\bv_2,W)}
\] 
consisting of elements $(F_{\bv_1,\bv_2})$ satisfying the following two conditions: (i) for each fixed $\bv_1$, $F_{\bv_1,\bv_2} = 0$
for all but finitely many $\bv_2$, and (ii) for each fixed $\bv_2$, $F_{\bv_1,\bv_2} = 0$ for all but finitely many $\bv_1$.
We use a similar convention for $K^A\bigl(\wti{\cZ}(W)\bigr)$.
Then, as in Subsection \ref{Subsection:Critical_conv._alg.},  
$K_A\bigl(\wti{\fM}(W)^2,f_{\ul{R}}^{(2)}\bigr)_{\wti{\cZ}(W)}$ and $K^A\bigl(\wti{\cZ}(W)\bigr)$ 
admit $\cA$-algebra structures by convolution.
We omit $\star$ if no confusion is likely.

For $i \in I$, let $\cV_i$ denote the vector bundle
\[ \bigsqcup_{V} \left(\wti{\bM}(V,W)_{\rs} \times_{G_V} V_i\right) \to \wti{\fM}(W),
\]
and $\cW_i$ the trivial bundle on $\wti{\fM}(W)$ with fiber $W_i$. 
We call $\cV_i$ and $\cW_i$ \textit{tautological bundles}.
These bundles are naturally $G_W \times \C^\times$-equivariant; see \cite[Section 2.9]{nakajima2001quiver}.
We use the same notation $\cV_i$ and $\cW_i$ for their classes in $K^A(\wti{\fM}(W)) = K_0\bigl(\Vect_A(\wti{\fM}(W))\bigr)$.

Let
\[ K_A\bigl(\wti{\fM}(W)^2,f_{\ul{R}}^{(2)}\bigr)_{\wti{\cZ}(W)}\, /\, \mathrm{tor} \subseteq K_A\bigl(\wti{\fM}(W)^{2},f_{\ul{R}}^{(2)}\bigr)_{\wti{\cZ}(W)} \otimes_\cA \C(q)
\]
be the image of $K_A\bigl(\wti{\fM}(W)^2,f_{\ul{R}}^{(2)}\bigr)_{\wti{\cZ}(W)}$ under the natural map to the right-hand side.
Define
\[ K_A\bigl(\wti{\fM}(W),f_{\ul{R}}\bigr)\,/\,\mathrm{tor} \ \ \ \text{and} \ \ \ K_A\bigl(\wti{\fM}(W),f_{\ul{R}}\bigr)_{\wti{\fL}(W)}\, /\, \mathrm{tor}
\]
similarly.

\begin{Prop}\label{Prop:VV_hom}
 \begin{itemize}
  \item[{\normalfont(1)}] There exists an $\cA$-algebra homomorphism 
  \begin{equation}\label{eq:algebra_hom}
    U_\cA(L\fg) \to K_A\bigl(\wti{\fM}(W)^2,f_{\ul{R}}^{(2)}\bigr)_{\wti{\cZ}(W)} \, / \, \mathrm{tor}.
  \end{equation}
  \item[{\normalfont(2)}] The $\cA$-algebra $U_\cA(L\fg)$ acts on $K_A\bigl(\wti{\fM}(W),f_{\ul{R}}\bigr)\, / \, \mathrm{tor}$ and $K_A\bigl(\wti{\fM}(W),f_{\ul{R}}\bigr)_{\wti{\fL}(W)}\, / \, \mathrm{tor}$.
 \end{itemize}
\end{Prop}

\begin{proof}
 In \cite[Theorem 4.1]{varagnolo2023non},  these assertions were proved under a special choice of $\ul{R}$; see Remark \ref{Rem:special_choice}.
 The proof in our setting is almost identical except for one point: 
 When verifying that the images of $x_{i,r}^{\pm}$ under the map \eqref{eq:algebra_hom} satisfy the relations \eqref{def_rel5},
 we need to apply Lemmas \ref{Lem:locally_nilp} and \ref{Lem:some_for_critical}, together with the identity
 \[ \crit\bigl(f^{(2)}_{\ul{R}}\bigr) = \crit(f_{\ul{R}})^2 \subseteq \wti{\fM}(W)^2,
 \]
 to ensure that the actions of $x_{i,0}^{\pm}$ on $K_A\bigl(\wti{\fM}(W)^2,f_{\ul{R}}^{(2)}\bigr)_{\wti{\cZ}(W)}$ are locally nilpotent.
\end{proof}

It follows from \cite[(4.6)]{varagnolo2023non}, together with Theorem \ref{Thm:VV}(2), \cite[Lemma 8.1.1]{nakajima2001quiver}, and \eqref{eq:commutativity},  
that the actions of the elements $\psi_{i,0}^\pm$ and $h_{i,\pm m}$ for $i \in I$ and $m \in \Z_{>0}$ on $K_A\bigl(\wti{\fM}(W),f_{\ul{R}}\bigr)\,/\,\mathrm{tor}$ 
and $K_A\bigl(\wti{\fM}(W),f_{\ul{R}}\bigr)_{\wti{\fL}(W)} \,/\,\mathrm{tor}$ are described as follows:
\begin{equation}\label{eq:explicit_action}
 \begin{aligned}
  \psi_{i,0}^{\pm}  &= \bigoplus_{\bv=(\bv_j) \in \Z_{\geq 0}^I} q_i^{\pm (\bw_i-\sum_j c_{ij} \bv_j)} \id_{{K_A(\wti{\fM}(\bv,W),f_{\ul{R}})}_*},\\
  h_{i,m}  &=\frac{[m]_{q_i}}{m}\psi^m(\cW_i - \sum_j [c_{ij}]_{q_i}\cV_j) \otimes^L -,\\ h_{i,-m}  &=\frac{[m]_{q_i}}{m}\psi^m(\cW_i^\vee - \sum_j [c_{ij}]_{q_i}\cV_j^\vee) \otimes^L -, 
 \end{aligned}
 \end{equation}
where $*$ is either omitted or $\wti{\fL}(\bv,W)$, and $\psi^m$ denotes the $m$-th Adams operation on $K_0\bigl(\Vect_A(\wti{\fM}(W))\bigr)$.

\begin{Lem}\label{Lem:finiteness_of_v}
  We have 
  \[ K_A\bigl(\wti{\fM}(\bv,W),f_{\ul{R}}\bigr) \, / \, \mathrm{tor} = 0 \ \ \ \text{and} \ \ \ K_A\bigl(\wti{\fM}(\bv,W),f_{\ul{R}}\bigr)_{\wti{\fL}(\bv,W)} \, / \, \mathrm{tor} = 0
  \]
  for all but finitely many $\bv \in \Z_{\geq 0}^I$.
\end{Lem}

\begin{proof}
  We show the assertion for $K_A(\wti{\fM}(W),f_{\ul{R}})$ only. The other case is similar.  
  As seen above, $K_A\bigl(\wti{\fM}(W),f_{\ul{R}}\bigr) \otimes_\cA \C(q)$ is of type $1$, and the elements $x_{i,0}^{\pm}$ act locally nilpotently on this module for all $i \in I$ by Lemmas \ref{Lem:locally_nilp} and \ref{Lem:some_for_critical}.
  Hence, by the representation theory of $U_q(\fg)$, this module is isomorphic to a direct sum of finite-dimensional $U_q(\fg)$-modules.
  Moreover, setting $\gl = \sum_i \bw_i \varpi_i$, the $P$-weight of $K_A\bigl(\wti{\fM}(\bv,W),f_{\ul{R}}\bigr) \otimes_\cA \C(q)$ is $\gl - \sum_i \bv_i\ga_i$.
  In particular,  the $P$-weight set of $K_A\bigl(\wti{\fM}(W),f_{\ul{R}}\bigr) \otimes_\cA \C(q)$ is contained in $\gl -Q^+$.
  Since this $P$-weight set is invariant under the action of the Weyl group of $\fg$, it follows that only finitely many $P$-weights occur,
  and the assertion follows.
\end{proof}

For each $i \in I$, let $W_i = \bigoplus_{k \in \Z} W_{i,k}$ be the weight space decomposition with respect to the cocharacter $\gs$
defined in \eqref{eq:sigma}; that is,
\[ W_{i,k}= \bigoplus_{r: \begin{smallmatrix} i_r=i, \\ D_r = k\end{smallmatrix}} \C w_r.
\]
With this grading, we henceforth regard $W$ as an object of $\bVI^\bullet$.
Set $\bw=\ul{\dim}\, W \in \Z_{\geq 0}^{I,\bullet}.$ 
Define $\wti{\fM}^\bullet(W)$ as in Subsection \ref{subsection:Graded_QV},
which is identified with the $A$-fixed point locus of $\wti{\fM}(W)$ by Lemma \ref{Lem:fixed}.
Set $\wti{\fL}^\bullet(W) = \wti{\fL}(W) \cap \wti{\fM}^\bullet(W)$. We have
\[ \wti{\fL}^\bullet(W) = \bigsqcup_{\bv \in \Z_{\geq 0}^{I,\bullet}} \wti{\fL}^\bullet(\bv,W) \ \ \ \text{where} \ \ \ \wti{\fL}^{\bullet}(\bv,W) = \wti{\fM}^{\bullet} (\bv,W) \cap \wti{\fL}(W).
\] 
We use the same notation $f_{\ul{R}}$ for its restriction to $\wti{\fM}^\bullet(W)$.

\begin{Cor}\label{Cor:localization}
  The $\C$-algebra $U_{\zeta}(L\fg)$ acts on 
  \[ K\bigl(\wti{\fM}^\bullet(W),f_{\ul{R}}\bigr)_{\wti{\fL}^\bullet(W)} \ \ \ \text{and} \ \ \  K\bigl(\wti{\fM}^{\bullet}(W),f_{\ul{R}}\bigr).
  \]
  Moreover, for $\bv=(\bv_{i,k}) \in \Z_{\geq 0}^{I,\bullet}$, the corresponding subspaces
   \[ K\bigl(\wti{\fM}^{\bullet}(\bv,W),f_{\ul{R}}\bigr)_{\wti{\fL}^{\bullet}(\bv,W)} \ \ \ \text{and} \ \ \ K\bigl(\wti{\fM}^\bullet(\bv, W),f_{\ul{R}}\bigr)
   \]
   are $\ell$-weight spaces with $\ell$-weight
  \[ \bfP_{\bv,\bw}=\prod_{i \in I} \left( \prod_{k \in \Z} \bfY_{i,k}^{\bw_{i,k}} \prod_{k \in \Z} \bfA_{i,k}^{-\bv_{i,k}}\right).
  \]
  There exists a finite set $T \subseteq P$ such that both spaces vanish unless $\cl(\bfP_{\bv,\bw}) \in T$.
\end{Cor}

\begin{proof}
 We give the proof for $K\bigl(\wti{\fM}^{\bullet}(W),f_{\ul{R}}\bigr)_{\wti{\fL}^\bullet(W)}$ only. The other case is similar.
 By Proposition \ref{Prop:VV_hom}, $U_\zeta(L\fg) = U_\cA(L\fg) \otimes_\cA \C_\zeta$ acts on $K_A\bigl(\wti{\fM}(W),f_{\ul{R}}\bigr)_{\wti{\fL}(W)}\, / \, \mathrm{tor} \otimes_\cA \C_\zeta$.
 Note that, by \eqref{eq:trivial_action}, $K_A\bigl(\wti{\fM}^\bullet(W),f_{\ul{R}}\bigr)_{\wti{\fL}^\bullet(W)}$ is a free $\cA$-module and that
 \[ K_A\bigl(\wti{\fM}^\bullet(W),f_{\ul{R}}\bigr)_{\wti{\fL}^\bullet(W)} \otimes_\cA \C_\zeta \stackrel{\sim}{\to} K\bigl(\wti{\fM}^\bullet(W),f_{\ul{R}}\bigr)_{\wti{\fL}^\bullet(W)}.
 \] 
 Hence, to show the first assertion, it is enough to verify that the inclusion $i\colon \wti{\fM}^\bullet(W) \to \wti{\fM}(W)$ induces an isomorphism
 \[ Ri_*\colon K_A\bigl(\wti{\fM}^\bullet(W),f_{\ul{R}}\bigr)_{\wti{\fL}^\bullet(W)} \otimes_\cA \C_\zeta \stackrel{\sim}{\to} K_A\bigl(\wti{\fM}(W),f_{\ul{R}}\bigr)_{\wti{\fL}(W)}\, / \, \mathrm{tor} \otimes_\cA \C_\zeta.
 \]
 The injectivity follows from \cite[Proposition 2.6]{varagnolo2023non}. 
 By \eqref{eq:commutativity_of_UR}, we have the commutative diagram
 \[ 
  \xymatrix@C=2cm{ 
    K^A\bigl(\wti{\fL}^\bullet(W)\bigr) \otimes_\cA \C_\zeta \ar[r]^(.45){\Upsilon} \ar[d]_{Ri_*} & K_A\bigl(\wti{\fM}^\bullet(W),f_{\ul{R}}\bigr)_{\wti{\fL}^{\bullet}(W)}  \otimes_\cA \C_\zeta \ar[d]^{Ri_*}\\
    K^A\bigl(\wti{\fL}(W)\bigr) \otimes_\cA \C_\zeta \ar[r]^(.45){\Upsilon}                             & K_A\bigl(\wti{\fM}(W), f_{\ul{R}}\bigr)_{\wti{\fL}(W)}\, / \, \mathrm{tor} \otimes_\cA \C_\zeta
  }
 \]
 Thus, the surjectivity of the right vertical map $Ri_*$ follows since the horizontal maps $\Upsilon$ are surjective  by Lemma \ref{Lem:VV_surjectivity}, and the left vertical map $Ri_*$ is surjective by
 the concentration theorem \cite{Thomason1987group}.
 The first assertion is proved.

 The second assertion follows from \eqref{eq:explicit_action} and Lemma \ref{Lem:ell_weights}, using the projection formula \eqref{eq:projection_formula} and \cite[Proposition 5.9.5]{CG97}.
 The third assertion follows from Lemma \ref{Lem:finiteness_of_v}.
\end{proof}

Set
\begin{equation}\label{eq:deg_short}
 D_k^{\pm} = D_k \pm d_{i_k} \ \ \ \text{for $0 \leq k \leq p$}.
\end{equation}
For later use, we introduce the following condition on $\ul{R}$.\\[5pt]
\noindent
\begin{minipage}[c]{0.1\textwidth}
  (C2)
\end{minipage}%
\begin{minipage}[c]{0.9\textwidth} 
 For any $1\leq k < \ell \leq p$ and any path $P$ from $i_k$ to $i_\ell$ in $\wti{Q}$ satisfying
 \begin{equation}\label{eq:equality_of_deg}
   \deg_1(P) = D_{\ell}^+ -D_{k}^-,
 \end{equation}
 we have 
 \begin{equation}\label{eq:inequality_of_deg}
  \deg_2(P) < \sum_{r=k+1}^\ell \deg_2(R_r) +2.
 \end{equation}
\end{minipage}\\[5pt]
The following lemma gives a simple sufficient condition for (C2).
Note that, if $R_k \in \C\ol{Q}$, $\deg_1(R_k)\leq 0$ is automatically satisfied whenever $R_k \neq 0$.

\begin{Lem}\label{Lem:C2}
 Assume that $\fg$ is not of type $C$ or $F_4$.
 If $R_k$ belongs to $\C\ol{Q}$ and $\deg_1(R_k) \leq 0$ for all $k$,
 then {\normalfont(C2)} is satisfied.
\end{Lem}

\begin{proof}
 Since $\fg$ is not of type $C$ or $F_4$, we have $b_{ij} = -d_{\max}$ for all $(i,j) \in \ol{O}$. 
 Hence any path $P$ in $\wti{Q}$ satisfies
 \[ \deg_1(P) \geq d_{\max}\deg_2(P),
 \]
  with equality if $P$ is a path in $\ol{Q}$. 
  In particular, we have 
  \[ \deg_1(R_k) \leq d_{\max}\deg_2(R_k) \ \ \ \text{for all $k$}
 \]
  by the assumption.  
  Let $1\leq k < \ell \leq p$, and $P$ be a path from $i_k$ to $i_\ell$  in $\wti{Q}$ satisfying \eqref{eq:equality_of_deg}. 
  Then we have
   \begin{align*}
      \deg_2(P) &\leq d_{\max}^{-1}\deg_1(P) = d_{\max}^{-1}(D_{\ell}^+-D_{k}^-)\\
        & = d_{\max}^{-1}\left(\sum_{r={k+1}}^\ell (\deg_1(R_r) -d_{i_{r-1}} - d_{i_r})  +  d_{i_k}+d_{i_\ell}\right)\\
        &\leq d_{\max}^{-1}\sum_{r={k+1}}^\ell \deg_1(R_r) \leq \sum_{r=k+1}^\ell \deg_2(R_r). 
   \end{align*}
   Hence \eqref{eq:inequality_of_deg} follows, and (C2) is satisfied.
\end{proof}


\begin{Lem}\label{Lem:coincidence_of_LM}
 Assume that {\normalfont(C2)} is satisfied.
 Then for any $\bv \in \Z_{\geq 0}^{I,\bullet}$, we have 
 \[ \wti{\fL}^\bullet (\bv,W) \cap \crit(f_{\ul{R}}) = \emptyset \ \ \text{if and only if} \ \ \wti{\fM}^\bullet(\bv,W)\cap \crit(f_{\ul{R}}) = \emptyset.
 \]
\end{Lem}

\begin{proof}
 The ``if'' direction is immediate. 
 For the opposite direction, we show that 
 \[ \wti{\fM}^\bullet(\bv,W) \cap \crit(f_{\ul{R}}) \neq \emptyset \ \ \ \text{implies} \ \ \ \wti{\fL}^\bullet(\bv,W) \cap 
     \crit(f_{\ul{R}}) \neq \emptyset.
  \]
Let $V \in \bVI^\bullet$ with $\ul{\dim}\, V = \bv$.
Suppose that $\ul{x} \in \wti{\fM}^\bullet(V,W) \cap \crit(f_{\ul{R}})$ for $x \in \bM^\bullet(V,W)_\rs$, and set $\ul{x}_0 = \wti{\pi}(\ul{x}) \in \wti{\fM}_0^\bullet(V,W)$.
Recall that the $\C^\times$-action $\diamond$ preserves $\crit(f_{\ul{R}})$.
Hence, it is enough to show that 
\[ \lim_{z \to 0} z \diamond \ul{x}_0 = 0,
 \]
since this implies, by the properness of $\wti{\pi}$, that $\lim_{z \to 0} z\diamond \ul{x}$ exists and lies in $\wti{\fL}^\bullet(V,W)\cap \crit(f_{\ul{R}})$.
Let $\{ \ggg_{\ell,k} \mid 0\leq k, \ell \leq p\}$ be the basis of $\End(W)$ defined by
\[ \ggg_{\ell,k}(w_r) = \gd_{rk}w_\ell \ \ \ \text{for $0\leq r \leq p$}.
\]
Let $\{\ggg_{\ell,k}^\vee \mid 0 \leq k,\ell \leq p\}$ denote the dual basis of $\End(W)^*$.
By \cite{lusztig1998quiver}, 
the coordinate ring of $\wti{\fM}^\bullet_0(V,W)$ is generated by the following functions:
  \begin{align*}
    f_C &= \Tr_{V}\, C \ \ \ \ \text{for a closed path $C$ in $\wti{Q}^\bullet$, and}\\
   f_{P}^{\ell,k} &=\big\langle \ggg_{\ell,k}^\vee, (a_{i_\ell},D_\ell^+)P (a^*_{i_k},D_k) \big\rangle \ \ \ \ \text{for $1\leq k,\ell \leq p$ 
      and a path $P$ in $\wti{Q}^\bullet$ from $(i_k,D_k^-)$ }\\
      &\hspace{153pt} \text{to $(i_\ell,D_\ell^+)$}.
  \end{align*}
  We have $\lim_{z \to 0} f_C(z\diamond \ul{x}_0) =0$ for any nontrivial closed path $C$ since $-\deg_2(C) >0$.
  For $1\leq k,\ell \leq p$ and any path $P$ as above, it follows from \eqref{eq:diamond} that 
  \[ \lim_{z\to 0} f_{P}^{\ell,k} (z \diamond \ul{x}_0) = \lim_{z \to 0} z^{M} f_{P}^{\ell,k}(\ul{x}_0), \ \ 
      M= \sum_{r=1}^\ell \deg_2(R_r) - \sum_{r=1}^k \deg_2(R_r) -\deg_2(P) +2.
  \]
   If $k \geq \ell$, then $M \geq 2$ is immediate,
   while if $k <\ell$, $M>0$ follows from (C2).
   Hence we have $\lim_{z \to 0 } f_{P}^{\ell,k} (z \diamond \ul{x}_0) =0$.
   We conclude that $\lim_{z \to 0} z \diamond \ul{x}_0 = 0$, as required. 
\end{proof}


\subsection{A sufficient condition for realization via critical $K$-theory}

Let $\Pi$ be the $\C$-algebra defined as the quotient of $\C\wti{Q}$ by the two-sided ideal generated by the following elements:
\begin{align*}
  \gee_i^{d_i^\vee}& \ \ (i \in I),  \ \ \ \ \gee_i^{-c_{ij}}\ga_{ij} -\ga_{ij}\gee_j^{-c_{ji}} \ \ \bigl((i,j) \in \ol{O}\bigr), \ \ \text{and}\\
  &\sum_{j:\, c_{ij}<0} \sum_{k=0}^{-c_{ij}-1} o_{ij} \gee_i^{-c_{ij}-1-k}\ga_{ij}\ga_{ji}\gee_i^{k} \ \ (i \in I).
\end{align*}
This is the \textit{generalized preprojective algebra} denoted by $\Pi({}^tC, d_{\max}D^{-1},O)$ in \cite{geiss2017quivers}.
For $S \in \C\wti{Q}$, denote by $\bar{S}$ its image under the canonical projection $\C\wti{Q} \to \Pi$. 
Since the above elements are homogeneous with respect to the bigrading \eqref{eq:bigrading}, $\Pi$ is a bigraded algebra.
In what follows, we mainly focus on the first grading and write
$\Pi_r$ $(r \in \Z)$ for the subspace consisting of elements of first degree $r$.

We now return to the setting of the previous subsection.
Recall the integers $D_k$ in \eqref{eq:bigrading_on_w}.
Set
\[ \bfP = \prod_{k=0}^p \bfY_{i_k,D_k} \in \cP^+_{\Z}.
\]

\begin{Thm}\label{Thm:Main_Thm}
  Assume that a sequence $i_0,\ldots,i_p$ of elements of $I$ and a sequence $\ul{R}=(R_1,\dots,R_p)$ of bihomogeneous elements in $\C\wti{Q}$ such that
  $R_k \in e_{i_k}\C\wti{Q} e_{i_{k-1}}$ for $1\leq k \leq p$ satisfy {\normalfont(C1)}, that 
  \begin{equation}\label{eq:negativeness}
    \deg_1(R_k) -d_{i_{k-1}} -d_{i_k} <0 \ \ \ \text{for all $k$},
  \end{equation}
  and that 
  \begin{equation}\label{eq:assumption_Thm}
   \bar{e}_{i_\ell}\Pi_{D_\ell^+-D_k^-}\bar{e}_{i_k} \subseteq  \bar{R}_\ell \Pi + \Pi \bar{\gee}_{i_k} \ \ \ \text{for all $0\leq k < \ell \leq p$}.
  \end{equation}
  Then the $U_\zeta(L\fg)$-module $K\bigl(\wti{\fM}^\bullet(W),f_{\ul{R}}\bigr)_{\wti{\fL}^\bullet(W)}$ is isomorphic to the simple module $L(\bfP)$.
  Moreover, if, in addition, $\ul{R}$ satisfies {\normalfont(C2)}, then $K\bigl(\wti{\fM}^\bullet(W),f_{\ul{R}}\bigr)$ is also isomorphic to $L(\bfP)$.
\end{Thm}

\begin{proof}
  Since $\wti{\fM}^\bullet(0,W)=\wti{\fL}^\bullet(0,W)$ is a point, $K\bigl(\wti{\fM}^\bullet(0,W),f_{\ul{R}}\bigr)_{\wti{\fL}^\bullet(0,W)}$ is $1$-dimensional.
  Hence, by Lemma \ref{Lem:elementary} and Corollary \ref{Cor:localization}, it suffices to prove, for the first assertion, that $K\bigl(\wti{\fM}^\bullet(\bv,W),f_{\ul{R}}\bigr)_{\wti{\fL}^\bullet(\bv,W)}=0$
  for nonzero $\bv \in \Z_{\geq 0}^{I,\bullet}$ such that $\bfP\prod_{i,r} \bfA_{i,r}^{-\bv_{i,r}}$ is dominant.
  By Lemma \ref{Lem:some_for_critical}, this reduces to showing that, for nonzero $\bv \in \Z_{\geq 0}^{I,\bullet}$,
  \[ \text{$\wti{\fL}^\bullet(\bv,W) \cap \crit(f_{\ul{R}}) =\emptyset$ \ \ \  if \ $\bfP\prod_{i,r} \bfA_{i,r}^{-\bv_{i,r}}$ is dominant.}
  \] 
  Once this is proved, the second assertion also follows from Lemma \ref{Lem:coincidence_of_LM}.

  Let $\bv \in \Z_{\geq 0}^{I,\bullet}$ be a nonzero element such that $\bfP\prod_{i,r} \bfA_{i,r}^{-\bv_{i,r}}$ is dominant.
  Choose $V \in \bVI^\bullet$ such that $\ul{\dim}\, V = \bv$, and suppose, for contradiction, that
  \[ \ul{x} \in \wti{\fL}^\bullet(V,W) \cap \crit(f_{\ul{R}}) \ \ \ \text{for some $x \in \wti{\bM}^\bullet(V,W)_\rs$}.
  \]
  For a path $P = h_q \cdots h_1$ in $\wti{Q}_f$ and $m \in \Z$, define a homomorphism $P_m$ from $V_{s(h_1),m}$ to $V_{t(h_q),m+\deg_1(P)}$ by
  \[ P_k = \Bigl(\bigl(h_q, m+\sum_{r=1}^{q-1}\deg_1(h_r)\bigr)(x)\Bigr) \cdots\Bigl((h_2,m+\deg_1(h_1))(x)\Bigr) \Bigl((h_1,m)(x)\Bigr),
  \]
  where $\bigl(h,m'\bigr)(x)$ for $(h,m') \in (\wti{Q}^\bullet_f)_1$ denotes the corresponding component of $x$.
  We extend the notation $P_k$ linearly to elements $P \in \C\wti{Q}_f$ homogeneous with respect to the first degree.

  Note that $(a^*_{i})_m = 0$ for all $(i,m) \in I^\bullet$ by Lemma \ref{Lem:identif_of_L}, and that the integers $D_k$ ($0 \leq k \leq p)$ are pairwise distinct by \eqref{eq:negativeness}; see \eqref{eq:bigrading_on_w}.
  Hence the following identities hold by Lemma \ref{Lem:defining_eq}:
  \begin{align}\label{eq:relations_Pi}
    & \left(\gee_i^{-c_{ij}}\ga_{ij}\right)_m= \left(\ga_{ij}\gee_j^{-c_{ji}}\right)_m \  \ \ \bigl((i,j)\in \ol{O},m \in \Z \bigr), \nonumber\\
    & \sum_{j:\, c_{ij}<0} \sum_{r=0}^{-c_{ij}-1} o_{ij}\left(\gee_i^{-c_{ij}-1-r}\ga_{ij}\ga_{ji}\gee_i^r\right)_m =0 \ \ \ (i\in I, m \in \Z),\\
    & \left(a_{i_{k-1}}\gee_{i_{k-1}}\right)_{D_{k-1}^-} = \ggg_k\left(a_{i_{k}}R_{k}\right)_{D_{k-1}^-} \ \ \ (1 \leq k \leq p). \nonumber
  \end{align}
  Choose $(j,t) \in I^\bullet$ so that
  \[ \bv_{j,t} >0 \ \ \ \text{and}  \ \ \ t + d_j = \max\{ r + d_i \in \Z \mid (i,r) \in I^\bullet, \ \bv_{i,r} >0 \}.
  \]
  Then we must have $(i_{k_0},D_{k_0}) = (j,t+d_j)$ for some $0\leq k_0 \leq p$ since $\bfP\prod_{i,r} \bfA_{i,r}^{-\bv_{i,r}}$ is dominant,
  and hence $j= i_{k_0}$ and $t=D_{k_0}^-$.
  Let $1\leq \ell \leq p$. 
  We prove by induction on $\ell$ that, for any path $P$ from $j$ to $i_\ell$ in $\wti{Q}$ such that $\deg_1(P) = D_{\ell}^+ - D_{k_0}^-$, we have
  \begin{equation}\label{eq:zeroness}
   \left(a_{i_\ell} P\right)_{D_{k_0}^-}  = 0\colon \ V_{j,D_{k_0}^-} \to W_{i_\ell,D_\ell}. 
  \end{equation}
  This contradicts the stability of $x$ and completes the proof.
  If $\ell \leq k_0$, \eqref{eq:negativeness} implies  $D_\ell \geq D_{k_0}$, and hence $V_{i_\ell,D_\ell^+} = 0$. Thus \eqref{eq:zeroness} follows.
  Assume that $\ell > k_0$, and let $P \in e_{i_\ell}\C\wti{Q}e_j$ be a path with $\deg_1(P) = D_\ell^+-D_{k_0}^-$.
  First, suppose that $\gee_i^{d_i^\vee}$ occurs as a subpath of $P$ for some $i\in I$; that is, suppose that
  \[ P=P^1\gee_i^{d_i^\vee}P^2
  \]
  for some paths $P^1$ and $P^2$.
  Then, by repeatedly applying the first relations in \eqref{eq:relations_Pi}, we obtain
  \[ P_k = \left(P^1 P^2 \gee_{j}^{d_j^\vee}\right)_k \ \ \ \text{for any $k \in \Z$}.
  \]
  Now consider an arbitrary path $P$. Using the above observation, together with the assumption \eqref{eq:assumption_Thm} and the first two relations in \eqref{eq:relations_Pi}, we see that there exist $Q_1, Q_2 \in \C\wti{Q}$ 
  such that 
  \[  P_{D_{k_0}^-} = \left(R_{\ell}Q_1 + Q_2 \gee_j\right)_{D_{k_0}^-}, \ \ \ \deg_1(Q_1)+ \deg_1(R_\ell) = \deg_1(Q_2) + 2d_j = D_\ell^+-D_{k_0}^-.
  \]
  Since $V_{j,D_{k_0}^+}=0$, $(\gee_j)_{D_{k_0}^-}=0$ follows.
  On the other hand, using the third relations of \eqref{eq:relations_Pi}, we have
  \[ \ggg_\ell\left(a_{i_\ell}R_\ell Q_1\right)_{D_{k_0}^-} = \left(a_{i_{\ell-1}}\gee_{i_{\ell-1}}Q_1\right)_{D_{k_0}^-} = 0
  \]
  by the induction hypothesis.
  Since $\ggg_\ell\colon W_{i_\ell,D_\ell} \to W_{i_{\ell-1},D_{\ell-1}}$ is an isomorphism, we have $\left(a_{i_\ell}R_\ell Q_1\right)_{D_{k_0}^-}=0$.
  Hence \eqref{eq:zeroness} is proved, as required.
\end{proof}

By the proof, we obtain the following sufficient condition for a finite-dimensional simple $U_\zeta(L\fg)$-module to be special.

\begin{Cor}\label{Cor:Corollary}
  Assume that a sequence $i_0,\ldots,i_p$ of elements of $I$ and a sequence $\ul{R}=(R_1,\dots,R_p)$ of bihomogeneous elements in $\C\wti{Q}$ such that
  $R_k \in e_{i_k}\C\wti{Q} e_{i_{k-1}}$ for $1\leq k \leq p$ satisfy {\normalfont(C1)}, \eqref{eq:negativeness} and \eqref{eq:assumption_Thm}.
  Fix $D_0 \in \Z$, and set
  \[ \bfP = \prod_{k=0}^p \bfY_{i_k,D_k} \ \ \ D_k= D_0 + \sum_{r=1}^k \bigl(\deg_1(R_r) -d_{i_{r-1}}-d_{i_r}\bigr).
  \]
  Then the simple $U_\zeta(L\fg)$-module $L(\bfP)$ is special. 
\end{Cor}

\begin{Rem}\normalfont
  This is not a necessary condition. 
  For example, suppose that $\fg$ is of type $C_3$ (recall that $d_1=d_2=1$ and $d_3=2$), and set $\ul{R} = (\ga_{23})$.
  Then, in $\Pi$, one can show that
  \[ \bar{\gee}_2\bar{\ga}_{21}\bar{\ga}_{12}\bar{\ga}_{23} \notin \bar{\ga}_{23}\Pi,
  \]
  and hence \eqref{eq:assumption_Thm} fails.
  On the other hand, one can also prove that $L(\bfY_{3,D_0}\bfY_{2,D_0-5})$ is special for every $D_0$, 
  by using the results in \cite{zbMATH06417500} or the Frenkel--Mukhin algorithm \cite{MR1810773}.
\end{Rem}


\section{Examples}

In this section, we present several examples satisfying the assumptions of Theorem \ref{Thm:Main_Thm}.
By the theorem, the corresponding simple modules are realized using critical $K$-theory.

Throughout this section, we assume that $\fg$ is not of type $D$ or $E$, and use the following notation. 
For $i,j \in I$ with $i<j$, let $r_{ji}$ and $\ell_{ij}$ denote the paths in $\wti{Q}$ defined by
\[ r_{ji} = \ga_{j,j-1}\cdots \ga_{i+1,i} \ \ \ \text{and} \ \ \ \ell_{ij} = \ga_{i,i+1}\cdots \ga_{j-1,j}.
\]
Set $r_{ii}=\ell_{ii} = e_i$ for $i \in I$.

\subsection{Snake modules}

First assume that $\fg$ is of type $A_n$.
For $i,j \in I$, define a subset $\mathbb{P}_{ji}$ of paths in $\wti{Q}$ as follows:
\[ \mathbb{P}_{ji} =\bigl\{ r_{ja}\ell_{ai} \bigm| \max\{1, i+j-n\} \leq a \leq \min\{i,j\}\bigr\}.
\]
The algebra $\Pi$ of type $A_n$ is generated by $\bar{r}_{ji}$ and $\bar{\ell}_{ij}$ for $1\leq i \leq j \leq n$, and the following identities hold:
\[ \bar{r}_{ja}\bar{\ell}_{ai} = \begin{cases} \bar{\ell}_{j,i+j-a}\bar{r}_{i+j-a,i} & \text{if $ \max\{1, i+j-n\} \leq a \leq \min\{i,j\}$},\\
                                                                       0                                                     & \text{if $1\leq a < \max\{1, i+j-n\} $}.
                                                \end{cases}
\]
For any $i,j \in I$, the image $\bar{\bP}_{ji}$ of $\bP_{ji}$ under the projection $\C\wti{Q}\to \Pi$ is a basis of $\bar{e}_j\Pi \bar{e}_i$; see \cite[Proposition 4.1]{erdmann1998hochschild}.

\begin{Prop}\label{Prop:Snake_A}
   Let $i_0,\ldots,i_p$ be a sequence of elements of $I$, and assume that $\ul{R} = (R_1,\ldots,R_p)$ satisfies
   \[ R_k \in \mathbb{P}_{i_k,i_{k-1}} \sqcup \{0\}  \ \ \ \text{for $1\leq k \leq p$}.
   \]
    For each $k$ such that $R_k = 0$, assume further that 
    \begin{equation}\label{eq:enough_negative}
     \deg_1(R_k) \in -\min\{i_{k-1}+i_k-2,2n-i_{k-1}-i_k\}-2\Z_{>0}.
    \end{equation}
    Then $\ul{R}$ satisfies  {\normalfont(C1)}, {\normalfont(C2)}, \eqref{eq:negativeness} and \eqref{eq:assumption_Thm}.
\end{Prop}

\begin{proof}
  (C1) is satisfied since $R_k \in \C\ol{Q}$ for all $k$, and \eqref{eq:negativeness} is immediate.
  (C2) follows from Lemma \ref{Lem:C2}.
  It remains to prove \eqref{eq:assumption_Thm}.  
  Note that \eqref{eq:enough_negative} ensures that all the vertices $(i_k',D_k)$ and $(i_k,D_k^{\pm})$ for $0\leq k \leq p$
  lie in the same connected component of $\wti{Q}_f$.

  Let $1\leq k < \ell \leq p$, and suppose that $R_\ell = r_{i_\ell, a}\ell_{a,i_{\ell-1}} \in \bP_{i_\ell, i_{\ell-1}}$ 
  for some $a \in I$. 
  If $r_{i_\ell, b} \ell_{b, i_k} \in \bP_{i_\ell, i_k}$ satisfies 
  \[ \deg_1(r_{i_\ell, b} \ell_{b, i_k}) = D_\ell^+-D_k^-,
  \]
  then we have 
  \begin{align*}
    -(i_k+i_\ell-2b) =D_\ell^+-D_k^- &\leq \deg_1(R_\ell) - |i_{\ell-1}-i_{\ell-2}|-\cdots -|i_{k+1}-i_k| \\
                                   &\leq  - (i_\ell+i_{\ell-1}-2a) -|i_{\ell-1}-i_k|.
  \end{align*}
  Hence  $b\leq a$ and $i_{\ell-1}-a+b \leq i_k$ follow, and we have
  \[ \bar{r}_{i_\ell, b}\bar{\ell}_{b, i_k} = \bar{r}_{i_\ell, a}\bar{\ell}_{a, i_{\ell-1}}\bar{r}_{i_{\ell-1},i_{\ell-1}-a+b}\bar{\ell}_{i_{\ell-1}-a+b,i_k} \in \bar{R}_\ell \Pi.
  \]
  If $R_\ell = 0$, a similar argument shows that $\bar{e}_{i_\ell}\Pi_{D_\ell^+-D_k^-}\bar{e}_{i_k} = 0$.
  Thus \eqref{eq:assumption_Thm} follows. 
\end{proof}

Next, assume that $\fg$ is of type $B_n$.
For $i,j \in I$, let $\bP_{ji}$ and $\bP_{ji}^+$ be the sets of paths in $\wti{Q}$ defined by
\[ \bP_{ji} =\{ r_{ja}\ell_{ai} \mid 1\leq a \leq \min\{i,j\}\} \ \ \text{and} \ \ \bP_{ji}^+=\{ r_{j,j-a}\ell_{j-a,n}\gee_nr_{ni}\mid 0\leq a < \min\{i,j\}\}.
\]
Note that 
\[ \deg_1(P) \in \begin{cases} 2(i+j)+4\Z & \text{if $P \in \bP_{ji}$},\\
                                                  2(i+j)+4\Z+2 & \text{if $P \in \bP_{ji}^+$}.
                           \end{cases}
\]
The algebra $\Pi$ of type $B_n$ is generated by $\bar{r}_{ji}$, $\bar{\ell}_{ij}$ for $1\leq i \leq j \leq n$ and $\bar{\gee}_n$, and the following identities hold:
$\bar{\gee}_n^2=0$, 
\begin{align*}
  \bar{\ell}_{ja}\bar{r}_{ai} &= \begin{cases} \bar{r}_{j,i+j-a}\bar{\ell}_{i+j-a,i} & \text{if $\max\{i,j\} \leq a \leq  \min\{n, i+j-1\}$}, \\ 
                                                                      0                                                   & \text{if $i+j \leq a \leq n$},
                                                \end{cases} \ \ \ \text{and}\\
  \bar{r}_{j,j-a}\bar{\ell}_{j-a,n}\bar{\gee}_n\bar{r}_{ni} &= \begin{cases} (-1)^a\bar{\ell}_{jn} \bar{\gee}_n \bar{r}_{n,i-a}\bar{\ell}_{i-a,i} & \text{if $0 \leq a < \min\{i,j\}$},\\
                                                                                        0                                                          & \text{if $i\leq a <j$}.
                                                                 \end{cases}
\end{align*}
Let $\bar{\bP}_{ji}$ and $\bar{\bP}^+_{ji}$ be the images under the projection $\C\wti{Q} \to \Pi$.

\begin{Lem}
  For any $i,j \in I$, the set $\bar{\bP}_{ji} \sqcup \bar{\bP}^+_{ji}$ is a basis of $\bar{e}_j\Pi\bar{e}_i$. 
\end{Lem}

\begin{proof}
  A direct inspection shows that $\bar{\bP}_{ji} \sqcup \bar{\bP}^+_{ji}$ spans $\bar{e}_j\Pi \bar{e}_i$ for each $i,j \in I$.
  By \cite[Theorems 1.3 and 1.7]{geiss2017quivers}, we have
  \begin{equation}\label{eq:dim}
   \dim_\C \Pi = \sum_{h \in \gD^\vee_+} \mathrm{ht}' (h) =\frac{1}{3}n(n+1)(2n+1),
  \end{equation}
  where $\gD^\vee_+$ denotes the set of positive coroots of $\fg$, and $\mathrm{ht}'\colon \gD^\vee_+ \to \Z_{>0}$ is defined as follows:
  if a positive coroot $h$ is written as $h = \sum_i r_i h_i$, then $\mathrm{ht}'(h)= \sum_{i=1}^{n-1}r_i+2r_n$.
  Since \eqref{eq:dim} coincides with the cardinality of  $\bigsqcup_{i,j} \bar{\bP}_{ji}\sqcup \bar{\bP}_{ji}^+$,
  the assertion follows.
\end{proof}

\begin{Prop}\label{Prop:Snake_B}
     Let $i_0,\ldots,i_p$ be a sequence of elements of $I$, and assume that $\ul{R} = (R_1,\ldots,R_p)$ satisfies
   \[ R_k \in \mathbb{P}_{i_k,i_{k-1}} \sqcup \{0\}  \ \ \ \text{for $1\leq k \leq p$}.
   \]
    For each $k$ such that $R_k = 0$, assume further that 
    \begin{equation}\label{eq:enough_B}
     \deg_1(R_k) \in -2(i_{k-1}+i_k)-4\Z_{\geq 0}.
    \end{equation}
    Then $\ul{R}$ satisfies  {\normalfont(C1)}, {\normalfont(C2)}, \eqref{eq:negativeness}, and \eqref{eq:assumption_Thm}.
\end{Prop}

\begin{proof}
 (C1), (C2), and \eqref{eq:negativeness} are immediate. We prove \eqref{eq:assumption_Thm}.
 Note that all the vertices $(i_k',D_k)$ and $(i_k,D_k^{\pm})$ lie in the same connected component of $\wti{Q}_f$ by \eqref{eq:enough_B}.

 Let $1\leq k < \ell \leq p$.
 If $D_\ell^+ - D_k^- \in 2(i_k+i_\ell) + 4\Z$, then $\bar{e}_{i_\ell}\Pi_{D_\ell^+-D_k^-}\bar{e}_{i_k}$ is spanned by at most one element of $\bar{\bP}_{i_\ell, i_k}$,
 and \eqref{eq:assumption_Thm} is verified by the same argument as in the proof of Proposition \ref{Prop:Snake_A}.
 Suppose now that this is not the case; that is, $D_\ell^+ -D_k^- \in 2(i_k+i_\ell)+4\Z+2$.
 Then we see from \eqref{eq:bigrading_on_w} that there must be some $m$ such that $k<m<\ell$ and $i_m =n$.
 Hence
 \begin{align*} D_\ell^+ -D_k^- &\leq \deg_1(R_\ell) -2\sum_{r=k+1}^{\ell-1}|i_{r}-i_{r-1}|\\
                                &\leq \deg_1(R_\ell) - 2(n-i_{\ell-1})-2(n-i_k),
 \end{align*}
 from which we easily deduce that $\bar{e}_{i_\ell} \Pi_{D_\ell^+-D_k^-}\bar{e}_{i_k} \subseteq \bar{R}_\ell\Pi+ \Pi\bar{\gee}_{i_k}$.
 The assertion is proved. 
\end{proof}

In conclusion, under the assumptions of either Propositions \ref{Prop:Snake_A} or \ref{Prop:Snake_B}, we have
\[ K\bigl(\wti{\fM}^\bullet(W), f_{\ul{R}}\bigr)_{\wti{\fL}^\bullet(W)} \cong L(\bfP) \cong K\bigl(\wti{\fM}^\bullet(W),f_{\ul{R}}\bigr)
\]
for $\bfP = \prod_{k=0}^p \bfY_{i_k,D_k}$.
The simple modules obtained in Propositions \ref{Prop:Snake_A} and \ref{Prop:Snake_B} are precisely
the snake modules introduced in \cite{zbMATH06084095} for types $A_n$ and $B_n$, respectively.
Thus all snake modules are realized as critical $K$-groups.
If, in addition, all $R_k$ are nonzero, then these modules are prime snake modules; see \cite[Proposition 3.1]{MR2960028}. 
Corollary \ref{Cor:Corollary} gives another proof that snake modules are special; see \cite[Theorem 6.1]{zbMATH06084095}.


\subsection{Minimal affinizations}

\begin{Prop}
  Assume that $\fg$ is of type $C_n$, $F_4$, or $G_2$, that $i_0\geq \cdots \geq i_p$ is a nonincreasing sequence of elements of $I$,
      and $R_k = \ell_{i_ki_{k-1}}$ for all $1\leq k \leq p$. 
      When $\fg$ is of type $C_n$ or $F_4$, we further assume that $n>i_0$.
    Then $\ul{R}=(R_1,\ldots,R_p)$ satisfies  {\normalfont(C1)}, {\normalfont(C2)}, \eqref{eq:negativeness},
    and \eqref{eq:assumption_Thm}. 
\end{Prop}

\begin{proof}
   (C1) and \eqref{eq:negativeness} are immediate.
   For any $1\leq k < \ell \leq p$, we easily see that every path $P$ from $i_k$ to $i_\ell$ in $\wti{Q}$ satisfies
   \[ \deg_2(P) \leq \deg_2(\ell_{i_\ell,i_k}) = - (i_k-i_\ell) = \sum_{r=k+1}^\ell \deg_2(R_r).
   \]
   Hence (C2) is satisfied.
   We easily deduce from the relations $r_{s,s-1}\ell_{s-1,s} = \ell_{s,s+1}r_{s+1,s}$ that 
   \[ \bar{e}_i \Pi \bar{e}_j \subseteq \bar{\ell}_{ij}\Pi \ \ \ \text{for $1\leq i \leq j \leq n'$},
   \]
   where $n' = n-1$ if $\fg$ is of type $C_n$ or $F_4$, and $n'=2$ if $\fg$ is of type $G_2$.
   Thus \eqref{eq:assumption_Thm} follows.
\end{proof}

The simple modules corresponding to this proposition form a subclass of the minimal affinizations introduced in
\cite{MR1347873,MR1402568}.
These modules were proved to be special in \cite[Theorems 3.8 and 3.9]{MR2342293}.

\def\cprime{$'$} \def\cprime{$'$} \def\cprime{$'$} \def\cprime{$'$}

\end{document}